\documentclass[letterpaper]{article}
\usepackage[preprint]{aaai2027}
\usepackage[hyphens]{url}
\usepackage{graphicx}
\usepackage{booktabs}
\usepackage{natbib}
\usepackage{caption}
\usepackage{enumitem}
\setlist[itemize]{topsep=2pt,itemsep=2pt,parsep=0pt,partopsep=0pt}
\usepackage{amsmath,amssymb,amsthm}
\usepackage{xcolor}

\newtheorem{theorem}{Theorem}
\newtheorem{proposition}{Proposition}
\newtheorem{lemma}{Lemma}
\theoremstyle{definition}
\newtheorem{assumption}{Assumption}
\newtheorem{definition}{Definition}
\newtheorem{example}{Example}
\newtheorem{remark}{Remark}

\newcommand{\R}{\mathbb{R}}

\title{First-Order Optimization via Curvature Separation:\\
Uncovering Larger Learning Rates and Sign-Based Updates for Deep Learning}
\author{Danqing Zhou\equalcontrib, Bowen Li\equalcontrib, Chuan He\equalcontrib}
\affiliations{Department of Mathematics, Link\"oping University, Sweden\\
danqing.zhou@liu.se, bowen.a.li@liu.se, chuan.he@liu.se}

\begin{document}
\maketitle

\begin{abstract}
We introduce \emph{curvature separation}: on compact sets, the curvature of a $C^1$, piecewise $C^2$ objective is bounded by a stationary term plus an excess term that vanishes with the gradient. Its scalar form permits larger learning rates as the excess decreases, while its diagonal and diagonal-operator forms yield coordinatewise and spectral preconditioners. When gradient-proportional terms dominate the curvature bounds, the resulting updates approximate signSGD and momentum-free Muon in coordinate and singular directions, respectively. Retaining the stationary curvature term motivates damped variants of both updates.
\end{abstract}





\section{Introduction}

Understanding pretraining optimizers is valuable: it helps explain their empirical behavior and can inform
the design of new ones. Many of these methods normalize their updates.
With exact gradients, signSGD updates all nonzero gradient coordinates
with a uniform step magnitude \citep{bernstein2018signsgd}, while Muon does the same along all nonzero singular modes of a momentum estimate of the matrix gradient \citep{jordan2024muon}. Both can be viewed as preconditioned gradient methods \citep{lau2025polargrad}, suggesting a connection between their normalization rules and the curvature of the objective. This raises a natural question: which curvature properties of deep-learning objectives explain the various normalized updates used by existing optimizers?

In this paper, we offer a unified perspective on this question through \emph{curvature separation}.
On compact sets, we bound the Hessian of a $C^1$, piecewise $C^2$
objective function by stationary curvature and an excess that vanishes with
the gradient. Piecewise Lipschitz Hessians and a piecewise linear
gradient error bound suffice to bound this excess linearly in the
gradient norm, giving a structural interpretation of generalized
smoothness \cite{zhang2020clipping}. Moreover, the scalar, coordinatewise, and subspace curvature separation bounds (Sections~\ref{sec:scalar}--\ref{sec:mdop-separation}) give adaptive step sizes and preconditioners with descent and iteration guarantees. They also identify conditions under which curvature-based updates approximate sign descent and momentum-free Muon, and explain the role of damping near stationary points.

Numerical results support this analysis; see
Section~\ref{sec:illustration}.
Stationary curvature determines the damping required
for local stability of normalized updates.
In neural-network experiments, curvature varies by
orders of magnitude across layers.
In language-model pretraining, the curvature scaling
along singular directions suggests a curvature-based
explanation for Muon's spectral normalization.

\subsection{Related work}
Prior studies connect clipped and normalized updates to the
generalized smoothness condition
$\|\nabla^2 f\|\le L_0+L_1\|\nabla f\|$
\citep{zhang2020clipping,li2023generalized}.
Sign descent and Muon can be interpreted as steepest descent with
respect to the $\ell_\infty$ and spectral norms, respectively
\citep{bernstein2024old}.
\citet{crawshaw2022signsgd} analyze generalized signSGD under
coordinatewise generalized smoothness. Most prior work assumes generalized smoothness for algorithm design and analysis. We derive this condition from regularity properties of
the objective and quantify the constants $L_0$ and $L_1$.
Further discussion of related work appears in
Appendix~\ref{app:related-work}.


\subsection{Setup and Notation}

Our main analysis assumes $f\in C^1$ and the following piecewise
regularity condition.

\setcounter{assumption}{-1}
\begin{assumption}[Piecewise $C^2$ regularity]\label{asp:basic-regularity}
There exist finitely many sets $\mathcal C_1,\ldots,\mathcal C_m$
that cover $\mathbb R^n$, have nonempty, pairwise disjoint interiors,
and satisfy $\mathcal C_j=\overline{\operatorname{int}\mathcal C_j}$
for all $j$. For each $j$, there exists an open neighborhood
$\mathcal U_j$ of $\mathcal C_j$ and a function
$f_j\in C^2(\mathcal U_j)$ such that $f=f_j$ on $\mathcal C_j$.
\end{assumption}

Let $[m]:=\{1,\ldots,m\}$. For any set $\mathcal A\subseteq\R^n$ and
$j\in[m]$, denote $\mathcal A_j:=\mathcal A\cap\mathcal C_j$. Let
$\mathcal S:=\{x\in\R^n:\nabla f(x)=0\}$ be the set of stationary points.
Unless stated otherwise, $\|\cdot\|$ denotes the Euclidean norm for
vectors and the spectral norm for matrices. We denote the $i$th coordinate of a vector $v$ by $[v]_i$ and the $(i,\ell)$ entry of a matrix $H$ by $[H]_{i\ell}$. When the vector or matrix has no subscript, we omit the brackets and write $v_i$ or $H_{i\ell}$, respectively. We take the supremum
of an empty family of nonnegative quantities to be zero.
Appendix~\ref{app:local-lipschitz-moduli} extends the analysis to
$f\in C^{1,1}_{\mathrm{loc}}$.




\section{Scalar Curvature Separation}\label{sec:scalar}

We show that every $C^1$, piecewise $C^2$ function
$f$ in the sense of Assumption~\ref{asp:basic-regularity} satisfies,
on every nonempty compact set $\Omega\subseteq\R^n$, the curvature separation bound
\begin{equation}
\|\nabla^2 f_j(x)\|\le\Gamma_\Omega+\omega_\Omega(\|\nabla f(x)\|)\label{eq:qualitative-curvature-bound}
\end{equation}
for any $j\in[m]$ and $x\in\Omega_j$, where $\Gamma_\Omega$ bounds the stationary curvature, and
$\omega_\Omega$ bounds the excess curvature and vanishes at zero. We define these two quantities in turn.

Fix a nonempty compact set $\Omega$. Within each smooth piece, we collect the stationary points nearest to points in $\Omega_j$ and use their Hessians as the reference:
\begin{align*}
\mathcal P_j(\Omega) & := \bigcup_{x\in\Omega_j} \operatorname*{arg\,min}_{z\in\mathcal S_j}\|x-z\|,\\
\Gamma_\Omega & := \sup_{j\in[m],\,z\in\mathcal P_j(\Omega)}\|\nabla^2 f_j(z)\|.
\end{align*}

The next lemma shows that  $\Gamma_\Omega$ is finite.
\begin{lemma}\label{lem:compact-stationary-projections}
Under Assumption~\ref{asp:basic-regularity}, each nonempty
$\mathcal P_j(\Omega)$ is compact. Consequently,
$\Gamma_\Omega<\infty$.
\end{lemma}

For any $t\ge0$, define the excess curvature modulus relative to $\Gamma_\Omega$ by
\begin{align}
\omega_\Omega(t)\mathrel{:=}\sup_{\substack{j\in[m],\, x\in\Omega_j\\
\|\nabla f(x)\| \le t}}(\|\nabla^2 f_j(x)\| -\Gamma_\Omega)_+.
\label{eq:scalar-omega}
\end{align}

The following proposition establishes the properties of $\omega_\Omega$ and the scalar curvature separation bound.

\begin{proposition}\label{prop:scalar-separation}
Under Assumption~\ref{asp:basic-regularity}, the modulus
$\omega_\Omega$ is finite, nonnegative, and nondecreasing, with
$\omega_\Omega(0)=0$ and
$\lim_{t\downarrow0}\omega_\Omega(t)=0$.
Moreover, the curvature bound~\eqref{eq:qualitative-curvature-bound}
holds.
\end{proposition}


The next theorem derives a qualitative generalized smoothness condition from the curvature separation bound~\eqref{eq:qualitative-curvature-bound}.

\begin{theorem}\label{thm:scalar-segment}
Suppose that Assumption~\ref{asp:basic-regularity} holds. Let
$\Omega\subseteq\R^n$ be nonempty, compact, and convex.
Then, for all $u,v\in\Omega$,
\begin{equation}\label{eq:qualitative-gradient-bound}
\|\nabla f(v)-\nabla f(u)\|\le[\Gamma_\Omega+\omega_\Omega(G_{u,v})]\|v-u\|,
\end{equation}
where $G_{u,v} := \max_{t\in[0,1]}\|\nabla f(u+t(v-u))\|$.
\end{theorem}

\subsection{Quantifying Excess Curvature}

We now quantify the scalar curvature separation under local
Lipschitz continuity of the piecewise Hessians and a linear
gradient error bound.

\begin{assumption}\label{asp:nonconvex-piecewise-hessian}
\begin{enumerate}
\item[(a)]
For each $j\in[m]$ and every compact set
$\Lambda\subseteq\mathcal U_j$, there exists $M_j(\Lambda)\ge0$
such that $\|\nabla^2 f_j(x)-\nabla^2 f_j(y)\|\le M_j(\Lambda)\|x-y\|$ for all $x,y\in\Lambda$.
\item[(b)]
For any nonempty compact set $\Omega\subseteq\R^n$ and
$j\in[m]$ with $\mathcal S_j\neq\varnothing$, there exists
$\kappa_j(\Omega)>0$ such that $\|\nabla f(x)\|\ge \kappa_j(\Omega)\operatorname{dist}(x,\mathcal S_j)$ for all $x\in\Omega_j$.
\end{enumerate}
\end{assumption}

Fix a nonempty compact set $\Omega\subseteq\R^n$, and let $M_j(\cdot)$ and $\kappa_j(\cdot)$ be as in
Assumption~\ref{asp:nonconvex-piecewise-hessian}(a)--(b).
For each $j\in[m]$ with $\Omega_j\neq\varnothing$, set
$\Lambda_j:=\Omega_j\cup\mathcal P_j(\Omega)$ and define
\begin{equation}\label{def:gradient-B}
\begin{aligned}
H_j(\Omega)&:=\begin{cases}
\frac{M_j(\Lambda_j)}{\kappa_j(\Omega)},
& \mathcal S_j\neq\varnothing,\\[6pt]
\frac{\max_{x\in\Omega_j}(
\|\nabla^2f_j(x)\|-\Gamma_\Omega)_+
        }{\min_{x\in\Omega_j}\|\nabla f(x)\|
        },
        & \mathcal S_j=\varnothing,
    \end{cases}\\
H_\Omega &:=\max_{j\in[m],\, \Omega_j\neq\varnothing}
    H_j(\Omega).
\end{aligned}
\end{equation}

The next proposition gives an explicit linear bound on $\omega_\Omega$.

\begin{proposition}\label{prop:gradient-excess-curvature-modulus}
Under Assumptions~\ref{asp:basic-regularity}
and~\ref{asp:nonconvex-piecewise-hessian}, $H_\Omega<\infty$ and $\omega_\Omega(t)\le H_\Omega t$ for all $t\ge0$.
\end{proposition}

\subsection{Larger Learning Rates}
We now use the quantitative scalar curvature separation to design a step size rule
for gradient descent. By Proposition~\ref{prop:gradient-excess-curvature-modulus},
$\omega_\Omega(t)\le H_\Omega t$ for all $t\ge0$. Hence
\eqref{eq:qualitative-curvature-bound} gives
\[
    \|\nabla^2 f_j(x)\|
    \le \Gamma_\Omega+H_\Omega\|\nabla f(x)\|
    \qquad \forall j\in[m],\, x\in\Omega_j.
\]

The next theorem gives an iteration bound for reaching \(\epsilon\)-stationarity with adaptive gradient descent.
\begin{theorem}\label{thm:scalar-descent}
Suppose that Assumptions~\ref{asp:basic-regularity}
and~\ref{asp:nonconvex-piecewise-hessian} hold.
Let $\Omega\subseteq\R^n$ be compact and convex, and let
$x_0\in\operatorname{int}\Omega$ satisfy
\begin{equation}\label{eq:workshop-boundary}
    f(x)\ge f(x_0)\qquad \text{for all } x\in\partial\Omega.
\end{equation}
At each nonstationary iterate, set
\begin{equation}\label{eq:scalar-step}
    x_{k+1}=x_k-
    \frac{\nabla f(x_k)}
    {\Gamma_\Omega+H_\Omega\|\nabla f(x_k)\|},
\end{equation}
and terminate if $\nabla f(x_k)=0$. Then every update segment
$[x_k,x_{k+1}]$ lies in $\operatorname{int}\Omega$. Let
$\Delta_\Omega\mathrel{:=}f(x_0)-\min_{x\in\Omega}f(x)$. For every
$\epsilon>0$, the hitting time
$T_\epsilon\mathrel{:=}\inf\{k\ge0:\|\nabla f(x_k)\|\le\epsilon\}$
satisfies
\begin{equation}\label{eq:scalar-rate}
    T_\epsilon\le
    \left\lceil 2\Delta_\Omega
    \left(\frac{\Gamma_\Omega}{\epsilon^2}
          +\frac{2H_\Omega}{\epsilon}\right)\right\rceil.
\end{equation}
\end{theorem}

\section{Diagonal Curvature Separation}\label{sec:diagonal-curvature}

Scalar curvature separation yields a single adaptive step size for all
coordinates. We now allow curvature bounds to vary across coordinates,
leading to diagonal preconditioning.

Throughout this section, absolute values, positive parts, and
inequalities for vectors are interpreted coordinatewise. We
use $\preceq$ to denote the Loewner order, $\mathbb S^n$
for the space of $n\times n$ symmetric matrices, $\mathbb D_+^n$ for
the $n\times n$ diagonal matrices with nonnegative entries, and
$\operatorname{Diag}(a)$ for the diagonal matrix with entries $a_i$.
For any positive semidefinite matrix $B$, denote $\|w\|_B:=(w^\top B w)^{1/2}$.

Let $f$ be a $C^1$, piecewise $C^2$ function satisfying
Assumption~\ref{asp:basic-regularity}, and fix a nonempty compact set
$\Omega\subseteq\R^n$. We show that, for every $j\in[m]$ and
$x\in\Omega_j$,
\begin{equation}\label{eq:diagonal-curvature-bound}
    -B_\Omega(|\nabla f(x)|)
    \preceq \nabla^2 f_j(x)
    \preceq B_\Omega(|\nabla f(x)|),
\end{equation}
where
\begin{equation}\label{def:diagonal-curvature-envelope}
    B_\Omega(a):=D_\Omega+\mathcal E_\Omega(a)
    \qquad \forall a\in\R_+^n.
\end{equation}
Here, $D_\Omega$ bounds the stationary curvature, and
$\mathcal E_\Omega(\cdot)$ bounds the excess curvature. Both matrices
are diagonal and positive semidefinite, and
$\mathcal E_\Omega(a)\to0$ as $a\to0$.

Since there is more than one way to bound a Hessian by a diagonal matrix, we introduce the following class of diagonal envelopes.

\begin{definition}
We say that a continuous map $R:\mathbb S^n\to\mathbb D_+^n$ is a \emph{diagonal envelope} if it satisfies $R(0)=0$ and $-R(H)\preceq H\preceq R(H)$ for all $H\in\mathbb S^n$. Denote $\rho_i(H):=[R(H)]_{ii}$ for each $i\in[n]$.
\end{definition}

The absolute row-sum envelope
$R(H)=\operatorname{Diag}(|H|\mathbf 1)$ is diagonally exact, meaning
$R(\operatorname{Diag}(h))=\operatorname{Diag}(|h|)$ for every $h\in\R^n$.
Example~\ref{ex:diagonal-envelope} in Appendix~\ref{app:proofs} also
gives the isotropic and minimum-norm envelopes.

We now fix a diagonal envelope $R$ and establish the curvature bound
\eqref{eq:diagonal-curvature-bound} with the separation
\eqref{def:diagonal-curvature-envelope}. For each nonempty compact set
$\Omega\subseteq\R^n$, define the stationary curvature vector
$d_\Omega$ and the excess curvature vector $e_\Omega(a)$, $a\in\mathbb R_+^n$, by
\begin{align}
    [d_\Omega]_i
    &:= \sup_{j\in[m],\,z\in\mathcal P_j(\Omega)}
        \rho_i(\nabla^2 f_j(z)),
    \label{eq:w-diag-stationary}\\
    [e_\Omega(a)]_i
    &:= \sup_{\substack{j\in[m],\,x\in\Omega_j\\
                        |\nabla f(x)|\le a}}
        (\rho_i(\nabla^2 f_j(x))-[d_\Omega]_i)_+.
    \label{eq:w-diag-excess}
\end{align}
For the separation in~\eqref{def:diagonal-curvature-envelope}, set
$D_\Omega:=\operatorname{Diag}(d_\Omega)$ and
$\mathcal E_\Omega(a):=\operatorname{Diag}(e_\Omega(a))$.
By Lemma~\ref{lem:compact-stationary-projections} and continuity of
the piecewise Hessians and $R$, each entry of $D_\Omega$ is finite.
The next proposition establishes the properties of $\mathcal E_\Omega$
and the diagonal curvature bound~\eqref{eq:diagonal-curvature-bound}.

\begin{proposition}
\label{prop:diagonal-curvature-separation}
Suppose that Assumption~\ref{asp:basic-regularity} holds. Fix a
diagonal envelope $R$ and a nonempty compact set $\Omega\subseteq\R^n$.
Then $\mathcal E_\Omega$ is finite and nondecreasing in the
coordinatewise order, with $\mathcal E_\Omega(0)=0$ and
$\mathcal E_\Omega(a)\to0$ as $a\to0$ in $\R_+^n$. Moreover, the curvature bound~\eqref{eq:diagonal-curvature-bound} holds.
\end{proposition}

The proof follows the argument in Proposition~\ref{prop:scalar-separation}.

The next theorem derives a qualitative diagonal generalized smoothness condition from the diagonal curvature separation bound~\eqref{eq:diagonal-curvature-bound}.

\begin{theorem}
\label{thm:qualitative-diagonal-grad-gs}
Suppose that Assumption~\ref{asp:basic-regularity} holds.
Let $\Omega\subseteq\R^n$ be nonempty, compact, and convex.
For $u,v\in\Omega$, let $a_i:=\max_{x\in[u,v]}|\partial_i f(x)|$ for all $i\in[n]$. Then, for all $w\in\R^n$,
\begin{equation}\label{eq:diagonal-grad-gs-bilinear}
    |\langle\nabla f(v)-\nabla f(u),w\rangle|
    \le \|v-u\|_{B_{\Omega}(a)}\,\|w\|_{B_{\Omega}(a)}.
\end{equation}
\end{theorem}

\subsection{Quantifying Excess Curvature}

We now quantify the diagonal curvature separation \eqref{eq:diagonal-curvature-bound} under local Lipschitz continuity of the envelope of the Hessian and a coordinatewise linear gradient error bound.

\begin{assumption}\label{asp:row-envelope-regularity}
\begin{enumerate}
\item[(a)]
For each $j\in[m]$ and every compact set $\Lambda\subseteq\mathcal U_j$,
there exists an entrywise nonnegative matrix $\mathbf L_j(\Lambda)\in\R^{n\times n}$
such that for all $x,y\in\Lambda$,
\begin{equation}\label{eq:row-envelope-holder}
    |\rho(\nabla^2 f_j(x))-\rho(\nabla^2 f_j(y))|
    \le \mathbf L_j(\Lambda)|x-y|.
\end{equation}

\item[(b)]
For every nonempty compact set $\Omega\subseteq\R^n$ and each
$j\in[m]$ with $\mathcal S_j\neq\varnothing$, there exists an
entrywise nonnegative matrix $\mathbf T_j(\Omega)\in\R^{n\times n}$
such that, for every $x\in\Omega_j$, some nearest stationary point $\pi_j(x)\in\operatorname*{arg\,min}_{z\in\mathcal S_j}\|x-z\|$ satisfies
\begin{equation}\label{eq:diag-component-error}
    |x-\pi_j(x)|\le\mathbf T_j(\Omega)|\nabla f(x)|.
\end{equation}
\end{enumerate}
\end{assumption}

Let $\Lambda_j:=\Omega_j\cup\mathcal P_j(\Omega)$ for each piece
meeting $\Omega$. Define $\widetilde{\mathcal E}_\Omega(a):=
\operatorname{Diag}(\max_j q_j(a))$, with a coordinatewise maximum over
these pieces and $q_j(a)=\mathbf L_j(\Lambda_j)\mathbf T_j(\Omega)a$
when $\mathcal S_j\ne\varnothing$. The full definition of $q_j$ is
given in Appendix~\ref{app:proofs}, Eq.~\eqref{def:row-envelope-power-correction}.

\begin{proposition}\label{prop:row-envelope-excess-curvature}
Under Assumptions~\ref{asp:basic-regularity}
and~\ref{asp:row-envelope-regularity},
$\widetilde{\mathcal E}_\Omega$ is finite, continuous, and
coordinatewise nondecreasing on $\R_+^n$, and
\begin{equation}\label{eq:row-envelope-excess-bound}
    \mathcal E_\Omega(a)\preceq\widetilde{\mathcal E}_\Omega(a)
    \qquad \forall a\in\R_+^n.
\end{equation}
Moreover, $\widetilde{\mathcal E}_\Omega(ta)
=t\widetilde{\mathcal E}_\Omega(a)$ for all $a\in\R_+^n$ and $t\ge0$.
\end{proposition}

For preconditioning, we define $\widehat{\mathcal E}_\Omega(a)
    :=c_\Omega\operatorname{Diag}(a)+\beta_\Omega\|a\|_\infty I$ for all $a\in\R_+^n$,
with the definitions of the coefficients given in Appendix~\ref{app:proofs}, Eq.~\eqref{def:row-envelope-simplified-coefficients}.

\begin{proposition}\label{prop:row-envelope-simplified-bound}
Under Assumptions~\ref{asp:basic-regularity}
and~\ref{asp:row-envelope-regularity}, the coefficients
$c_\Omega$ and $\beta_\Omega$ are finite and nonnegative, and
\begin{equation}\label{eq:row-envelope-simplified-bound}
    \widetilde{\mathcal E}_\Omega(a)
    \preceq\widehat{\mathcal E}_\Omega(a)
    \qquad \forall a\in\R_+^n.
\end{equation}
\end{proposition}

For the isotropic envelope, one may choose $c_\Omega=0$ by taking
identical rows in each $\mathbf L_j$.

\subsection{Diagonal Preconditioning}
We now use diagonal curvature separation to derive a diagonally
preconditioned gradient method. Define
\[
    \widehat B_\Omega(a)
    :=D_\Omega+c_\Omega\operatorname{Diag}(a)
      +\beta_\Omega\|a\|_\infty I.
\]
To control curvature along an update segment, we choose $a$ to bound
the gradient magnitude in each coordinate throughout the step.
A change in coordinate $\ell$ can affect gradient component $i$
through the Hessian entry $[\nabla^2 f_j(x)]_{i\ell}$. To account for these
interactions, suppose a known matrix $C_\Omega\in\R_+^{n\times n}$ satisfies
\begin{equation}\label{eq:diag-unit-coupling}
    |[\nabla^2 f_j(x)]_{i\ell}|
    \le [C_\Omega]_{i\ell}[\widehat B_\Omega(|\nabla f(x)|)]_{\ell\ell}
\end{equation}
{for all $j\in[m]$, $x\in\Omega_j$, and $i,\ell\in[n]$.} For example, one may take $\widehat C_\Omega:=I+\theta_\Omega(\mathbf 1\mathbf 1^\top-I)$, where $\theta_\Omega\ge0$ satisfies $|[\nabla^2 f_j(x)]_{i\ell}|\le\theta_\Omega[\widehat B_\Omega(|\nabla f(x)|)]_{\ell\ell}$ for all $j\in[m]$, $x\in\Omega_j$ and $i\ne\ell$. The diagonal entries $i=\ell$ satisfy~\eqref{eq:diag-unit-coupling}
with coefficient one, by~\eqref{eq:diagonal-curvature-bound} and
$B_\Omega\preceq\widehat B_\Omega$
(Proposition~\ref{prop:row-envelope-simplified-bound}).
For diagonal Hessians, we may take $\theta_\Omega=0$, giving
$\widehat C_\Omega=I$.

Using the diagonal curvature bound and the coupling matrix \(\widehat C_\Omega\), we define the following diagonally preconditioned gradient method. At iteration $k$, stop if $\nabla f(x_k)=0$. Otherwise, for any $i\in[n]$, set $[a_k]_i := (2-\theta_\Omega)|\partial_i f(x_k)|+\theta_\Omega\|\nabla f(x_k)\|_1$.
Equivalently, $a_k=(I+\widehat C_\Omega)|\nabla f(x_k)|$.
Then, for each \(i\in[n]\), the diagonally preconditioned update is given by
\begin{equation}\label{eq:diag-unit-method}
    [x_{k+1}]_i
    =[x_k]_i
     -\frac{\partial_i f(x_k)}
            {[d_\Omega]_i+c_\Omega[a_k]_i+\beta_\Omega\|a_k\|_\infty},
\end{equation}
where a zero denominator leaves the coordinate unchanged,
as prescribed by the Moore--Penrose pseudoinverse.

\begin{remark}
Let $g_i:=\partial_i f(x_k)$. With the exact gradient, the signSGD
update~\citep{bernstein2018signsgd} becomes $[x_{k+1}]_i=[x_k]_i-\eta_k\operatorname{sign}(g_i)$.
For each $g_i\ne0$, our update~\eqref{eq:diag-unit-method} can be
written as
\[
    [x_{k+1}]_i
    =[x_k]_i-\frac{\operatorname{sign}(g_i)}
                   {2c_\Omega+[r_k]_i/|g_i|},
\]
where $[r_k]_i:=[d_\Omega]_i+c_\Omega\theta_\Omega\sum_{\ell\ne i}|g_\ell|+\beta_\Omega\|a_k\|_\infty$. Suppose $c_\Omega>0$. For each $i$ with $g_i\ne0$, the step in
coordinate $i$ has sign $-\operatorname{sign}(g_i)$ and magnitude
close to $1/(2c_\Omega)$ whenever $[r_k]_i\ll 2c_\Omega|g_i|$.
By the definition of $r_k$, this requires $[d_\Omega]_i+\beta_\Omega\|a_k\|_\infty\ll 2c_\Omega|g_i|$ and $\theta_\Omega\sum_{\ell\ne i}|g_\ell|\ll 2|g_i|$. If these conditions hold on every nonzero gradient coordinate, then
full-gradient signSGD with $\eta_k=1/(2c_\Omega)$ approximates
our update. When all $n$ gradient magnitudes are comparable,
the coupling condition requires $\theta_\Omega(n-1)\ll 2$.
Moreover, since $\|a_k\|_\infty\ge 2\|g\|_\infty$, the last
condition requires $|g_i|/\|g\|_\infty\gg\beta_\Omega/c_\Omega$
on each nonzero coordinate.
\end{remark}

The following theorem bounds the number of iterations needed to reach
a preconditioned gradient norm of at most $\epsilon$.

\begin{theorem}\label{thm:diagonal-descent}
Suppose that Assumptions~\ref{asp:basic-regularity}
and~\ref{asp:row-envelope-regularity} hold and that
$\widehat C_\Omega$ satisfies~\eqref{eq:diag-unit-coupling}.
Let $\Omega\subseteq\R^n$ be compact and convex, and let
$x_0\in\operatorname{int}\Omega$ satisfy
\begin{align}\label{eq:diag-unit-boundary}
    f(x)\ge f(x_0)\qquad\forall x\in\partial\Omega.
\end{align}
Then every update segment of~\eqref{eq:diag-unit-method} lies in
$\operatorname{int}\Omega$. Denote $P_k:=\widehat B_\Omega(a_k)$ and
$\Delta_\Omega:=f(x_0)-\min_{x\in\Omega}f(x)$.
For every $\epsilon>0$, the hitting time $T_\epsilon:=\inf\{k\ge0:
\|\nabla f(x_k)\|_{P_k^\dagger}\le\epsilon\}$
satisfies
\begin{equation}\label{eq:diag-unit-rate}
    T_\epsilon
    \le \left\lceil\frac{2\Delta_\Omega}{\epsilon^2}\right\rceil,
\end{equation}
where the residual is zero at a stationary iterate.
\end{theorem}

\section{Diagonal Operator Curvature Separation}
\label{sec:mdop-separation}

Since many neural network layers have matrix-variate weight parameters, we extend curvature separation to matrix variables by bounding the Hessian with operators that scale each subspace of a fixed orthogonal decomposition by a single factor. We call these operators diagonal with respect to the decomposition.

Let $\mathbb V:=\mathbb R^{p\times q}$ be equipped with the trace
inner product $\langle U,V\rangle:=\operatorname{tr}(U^\top V)$. Let $\nabla f(X)$ denote the gradient of $f$ with respect to the trace inner product, so that its directional derivative $Df(X)[Z]=\langle\nabla f(X),Z\rangle$ for every $Z\in\mathbb V$. For each smooth piece $f_j$, let $\nabla^2 f_j(X)$ denote its self-adjoint Hessian operator on $\mathbb V$. For self-adjoint operators, $\mathsf A\preceq\mathsf B$ means $\langle Z,\mathsf A[Z]\rangle\le\langle Z,\mathsf B[Z]\rangle$ for every $Z\in\mathbb V$. Let $\mathsf I$ be the identity operator, and let $\|\cdot\|_{F\to F}$ be the operator norm induced by $\|\cdot\|_F$. For any positive semidefinite operator $\mathsf B$, we denote $\|W\|_{\mathsf B}^2:=\langle W,\mathsf B[W]\rangle$.

Now we assume that $f:\mathbb V\to\mathbb R$ is a $C^1$, piecewise $C^2$ function
in the sense of Assumption~\ref{asp:basic-regularity} under vectorization. Fix a nonempty compact set $\Omega\mathrel{\subseteq}\mathbb V$, and also an orthogonal decomposition
$\mathbb V=\mathbb V_1\oplus\cdots\oplus\mathbb V_s$. Let $\Pi_i$ be the orthogonal projector onto $\mathbb V_i$, and define $|Z|_\Pi:=(\|\Pi_i Z\|_F)_{i=1}^s$ for all $Z\in\mathbb V$. We show that, for every $j\in[m]$ and $X\in\Omega_j$,
\begin{equation}\label{eq:mdop-curvature-bound}
-\mathsf B_\Omega(|\nabla f(X)|_\Pi)
\preceq \nabla^2 f_j(X)
\preceq \mathsf B_\Omega(|\nabla f(X)|_\Pi),
\end{equation}
where
\begin{equation}\label{def:mdop-curvature-envelope}
\mathsf B_\Omega(a)
    :=\mathsf D_\Omega+\mathsf E_\Omega(a)
    \qquad \forall a\in\mathbb R_+^s.
\end{equation}
The operators $\mathsf D_\Omega$ and $\mathsf E_\Omega(a)$ bound
the stationary and excess curvature, respectively. Both are positive
semidefinite and diagonal with respect to the chosen decomposition,
and $\|\mathsf E_\Omega(a)\|_{F\to F}\to0$ as $a\to0$.

A Hessian operator admits several diagonal bounds. To describe them,
let $\mathbb S(\mathbb V)$ denote the self-adjoint operators on
$\mathbb V$, and let $\mathbb D_+(\Pi):=\{\mathsf D(b):b\in\mathbb R_+^s\}$ and $\mathsf D(b):=\sum_{i=1}^s b_i\Pi_i$.

\begin{definition}
A continuous map $\mathsf R:\mathbb S(\mathbb V)\to\mathbb D_+(\Pi)$
is a \emph{diagonal operator envelope} if $\mathsf R(0)=0$ and $-\mathsf R(\mathsf H)\preceq\mathsf H\preceq\mathsf R(\mathsf H)$ for all $\mathsf H\in\mathbb S(\mathbb V)$. Let $\mathsf R(\mathsf H)=\mathsf D(\rho(\mathsf H))$, where
$\rho_i(\mathsf H)$ is the weight assigned to $\mathbb V_i$.
\end{definition}

The block row-sum envelope has weights $\rho_i(\mathsf H)=\sum_{\ell=1}^s\|\Pi_i\mathsf H\Pi_\ell\|_{F\to F}$ and is diagonally exact: $\mathsf R(\mathsf D(h))=\mathsf D(|h|)$ for all $h\in\R^s$. Example~\ref{ex:operator-envelope} in Appendix~\ref{app:proofs} also gives the isotropic and minimum-norm envelopes.

We now fix a diagonal operator envelope $\mathsf R$ and establish
the curvature bound~\eqref{eq:mdop-curvature-bound} with the
separation~\eqref{def:mdop-curvature-envelope}. For each nonempty
compact set $\Omega\subseteq\mathbb V$, let $\mathcal P_j(\Omega)$
denote the stationary projection set defined using the Frobenius norm.
For $a\in\mathbb R_+^s$, define the stationary curvature vector
$d_\Omega$ and the excess curvature vector $e_\Omega(a)$ by
\begin{align}
    [d_\Omega]_i
    &:= \sup_{j\in[m],\,Z\in\mathcal P_j(\Omega)}
        \rho_i(\nabla^2 f_j(Z)),
    \label{eq:mdop-stationary}\\
    [e_\Omega(a)]_i
    &:= \sup_{\substack{j\in[m],\,X\in\Omega_j\\
                        |\nabla f(X)|_\Pi\le a}}
        (\rho_i(\nabla^2 f_j(X))-[d_\Omega]_i)_+,
    \label{eq:mdop-excess}
\end{align}
for $i\in[s]$, with empty suprema taken as zero.
The corresponding diagonal operators are
$\mathsf D_\Omega:=\mathsf D(d_\Omega)$ and
$\mathsf E_\Omega(a):=\mathsf D(e_\Omega(a))$.
By Lemma~\ref{lem:compact-stationary-projections} and continuity of
the piecewise Hessians and $\mathsf R$, each $[d_{\Omega}]_i$ is finite. The following proposition establishes the properties of $\mathsf E_\Omega$
and the diagonal curvature bound~\eqref{eq:mdop-curvature-bound}.

\begin{proposition}\label{prop:mdop-separation}
Suppose that Assumption~\ref{asp:basic-regularity} holds.
Fix a diagonal operator envelope $\mathsf R$ and a nonempty compact
set $\Omega\mathrel{\subseteq}\mathbb V$. Then $\mathsf E_\Omega(a)$ is finite
for every $a\in\mathbb R_+^s$, and
$\mathsf E_\Omega(a)\preceq\mathsf E_\Omega(b)$ whenever $0\le a\le b$.
Moreover, $\mathsf E_\Omega(0)=0$ and
$\|\mathsf E_\Omega(a)\|_{F\to F}\to0$ as $a\to0$, and
\eqref{eq:mdop-curvature-bound} holds.
\end{proposition}

The proof follows the argument of
Proposition~\ref{prop:diagonal-curvature-separation}, using
$\| |Z|_\Pi \|=\|Z\|_F$ for every $Z\in\mathbb V$.

The next theorem gives a qualitative generalized smoothness bound
in the geometry induced by the diagonal operator curvature separation.

\begin{theorem}\label{thm:mdop-segment}
Suppose that Assumption~\ref{asp:basic-regularity} holds.
Let $\Omega\subseteq\mathbb V$ be nonempty, compact, and convex.
For $X,Y\in\Omega$, let $a_i:=\max_{Z\in[X,Y]}\|\Pi_i\nabla f(Z)\|_F$ for each $i\in[s]$. Then, for every $W\in\mathbb V$,
\begin{equation}\label{eq:mdop-grad-gs-bilinear}
    |\langle\nabla f(Y)-\nabla f(X),W\rangle|
    \le \|Y-X\|_{\mathsf B_\Omega(a)}
        \|W\|_{\mathsf B_\Omega(a)}.
\end{equation}
\end{theorem}

\subsection{Quantifying Excess Curvature}

We now quantify the diagonal operator curvature separation
in~\eqref{eq:mdop-curvature-bound} under local Lipschitz continuity
of the envelope coefficients and a linear gradient error bound
across the subspaces $\mathbb V_1,\ldots,\mathbb V_s$.

\begin{assumption}\label{asp:mdop-regularity}
\begin{enumerate}
\item[(a)]
For each $j\in[m]$ and every compact set
$\Lambda\subseteq\mathcal U_j$, there exists an entrywise nonnegative
matrix $\mathbf L_j(\Lambda)\in\mathbb R^{s\times s}$ such that for any $X,Y\in\Lambda$,
\begin{equation}\label{eq:mdop-envelope-lipschitz}
|\rho(\nabla^2 f_j(X))-\rho(\nabla^2 f_j(Y))| \le \mathbf L_j(\Lambda)|X-Y|_\Pi.
\end{equation}

\item[(b)]
For every nonempty compact set $\Omega\subseteq\mathbb V$ and each
$j\in[m]$ with $\mathcal S_j\ne\varnothing$, there exists an
entrywise nonnegative matrix $\mathbf T_j(\Omega)\in\mathbb R^{s\times s}$
such that every $X\in\Omega_j$ admits a nearest stationary point
$\pi_j(X)\in\operatorname*{arg\,min}_{Z\in\mathcal S_j}\|X-Z\|_F$
satisfying
\begin{equation}\label{eq:mdop-gradient-error}
    |X-\pi_j(X)|_\Pi
    \le \mathbf T_j(\Omega)|\nabla f(X)|_\Pi.
\end{equation}
\end{enumerate}
\end{assumption}

Let $\Lambda_j:=\Omega_j\cup\mathcal P_j(\Omega)$ for each piece
meeting $\Omega$. Define $\widetilde{\mathsf E}_\Omega(a):=
\mathsf D(\max_j q_j(a))$, with a coordinatewise maximum over these
pieces and $q_j(a)=\mathbf L_j(\Lambda_j)\mathbf T_j(\Omega)a$ when
$\mathcal S_j\ne\varnothing$. See Appendix~\ref{app:proofs},
Eq.~\eqref{def:mdop-correction}, for the full definition of $q_j$.

\begin{proposition}\label{prop:mdop-excess-bound}
Under Assumptions~\ref{asp:basic-regularity}
and~\ref{asp:mdop-regularity},
\begin{equation}\label{eq:mdop-excess-bound}
    \mathsf E_\Omega(a)\preceq\widetilde{\mathsf E}_\Omega(a)
    \qquad\forall a\in\mathbb R_+^s.
\end{equation}
Moreover, $\widetilde{\mathsf E}_\Omega$ is finite, continuous,
and nondecreasing in the coordinatewise order, with
$\widetilde{\mathsf E}_\Omega(ta)=t\widetilde{\mathsf E}_\Omega(a)$
for all $a\in\mathbb R_+^s$ and $t\ge0$.
\end{proposition}

For preconditioning, define $\widehat{\mathsf E}_\Omega(a):=c_\Omega\mathsf D(a)+\beta_\Omega\|a\|_\infty\mathsf I$ for all $a\in\R_+^s$, with the definition of the coefficients given in Appendix~\ref{app:proofs}, Eq.~\eqref{def:mdop-structured-coefficients}.

\begin{proposition}\label{prop:mdop-structured-bound}
Under Assumptions~\ref{asp:basic-regularity}
and~\ref{asp:mdop-regularity}, the coefficients $c_\Omega$ and
$\beta_\Omega$ are finite and nonnegative, and
\begin{equation}\label{eq:mdop-structured-bound}
    \widetilde{\mathsf E}_\Omega(a)
    \preceq\widehat{\mathsf E}_\Omega(a)
    \qquad\forall a\in\mathbb R_+^s.
\end{equation}
\end{proposition}

\subsection{Diagonal Operator Preconditioning}

We use diagonal operator curvature separation to assign a step size
to each subspace $\mathbb V_i$. Define
\[
    \widehat{\mathsf B}_\Omega(a)
    :=\mathsf D_\Omega+c_\Omega\mathsf D(a)
      +\beta_\Omega\|a\|_\infty\mathsf I\qquad\forall a\in\mathbb R_+^s.
\]
On each $\mathbb V_i$, $i\in[s]$, this operator acts by multiplication by $[b(a)]_i:=[d_\Omega]_i+c_\Omega a_i+\beta_\Omega\|a\|_\infty$.

We choose $a$ such that $\|\Pi_i\nabla f(Y)\|_F\le a_i$ for every
$i\in[s]$ and every point $Y$ on the update segment. To obtain such
a bound, we account for how a step in one subspace changes the
gradient in another. On piece $j$, the derivative of the projected
gradient $\Pi_i\nabla f_j$ at $X$ in a direction $Z\in\mathbb V_\ell$
is $\Pi_i(\nabla^2 f_j(X)[Z])$. Thus,
$\|\Pi_i\nabla^2 f_j(X)\Pi_\ell\|_{F\to F}$ measures the largest
rate of change of this projected gradient over unit directions in
$\mathbb V_\ell$.

Since the update scales each step component by the reciprocal of
its own curvature weight, we bound this interaction relative to
the weight $b_\ell$ of the source subspace $\mathbb V_\ell$.
Specifically, assume that a known matrix
$C_\Omega\in\mathbb R_+^{s\times s}$ satisfies
\begin{equation}\label{eq:mdop-coupling}
    \|\Pi_i\nabla^2 f_j(X)\Pi_\ell\|_{F\to F}
    \le [C_\Omega]_{i\ell}\,[b(|\nabla f(X)|_\Pi)]_\ell
\end{equation}
for every $j\in[m]$, $X\in\Omega_j$, and $i, \ell\in[s]$. For example, one may take $\widehat C_\Omega:=I_s+\theta_\Omega(\mathbf 1\mathbf 1^\top-I_s)$, where $\theta_\Omega\ge0$ is chosen so that $\|\Pi_i\nabla^2 f_j(X)\Pi_\ell\|_{F\to F}\le \theta_\Omega[b(|\nabla f(X)|_\Pi)]_\ell$ for every $j\in[m]$, $X\in\Omega_j$, and distinct $i,\ell\in[s]$.
For $i=\ell$, the two-sided curvature bound gives
\eqref{eq:mdop-coupling} with coefficient one. If every piecewise
Hessian preserves each subspace $\mathbb V_i$, all off-diagonal
blocks vanish, and we may take $\theta_\Omega=0$.

At iteration $k$, stop if $\nabla f(X_k)=0$. Otherwise, choose an
orthogonal decomposition $\mathbb V=\bigoplus_{i=1}^{s_k}\mathbb V_{k,i}$ and $|Z|_{\Pi_k}:=(\|\Pi_{k,i}Z\|_F)_{i=1}^{s_k}$, where $\Pi_{k,i}$ is the orthogonal projector onto $\mathbb V_{k,i}$.
The decomposition may depend on $\nabla f(X_k)$ and is held fixed
throughout the update segment. For this decomposition, denote
\[
\begin{aligned}
    [b_k(a)]_i
    &:= [d_k]_i+c_k a_i+\beta_k\|a\|_\infty
    \qquad \forall i\in[s_k],\\
    \widehat{\mathsf B}_k(a)
    &:= \sum_{i=1}^{s_k}[b_k(a)]_i\,\Pi_{k,i},
\end{aligned}
\]
where the coefficients are chosen on $\Omega$ as above. Let $C_k$
be a coupling matrix satisfying~\eqref{eq:mdop-coupling} for the
projectors $\Pi_{k,i}$ and weights $[b_{k}(\cdot)]_i$.

Denote $a_k:=(I_{s_k}+C_k)|\nabla f(X_k)|_{\Pi_k}$. For
$C_k=I_{s_k}+\theta_k(\mathbf 1\mathbf 1^\top-I_{s_k})$, we have for any $i\in[s_k]$,
\[
    [a_k]_i
    =2\|\Pi_{k,i}\nabla f(X_k)\|_F
     +\theta_k\sum_{\ell\ne i}\|\Pi_{k,\ell}\nabla f(X_k)\|_F.
\]
With $\mathsf P_k:=\widehat{\mathsf B}_k(a_k)$, the update is
\begin{equation}\label{eq:mdop-update}
\begin{aligned}
    X_{k+1}
    &=X_k-\mathsf P_k^\dagger[\nabla f(X_k)]\\
    &=X_k-\sum_{\substack{i\in[s_k]\\ [b_k(a_k)]_i>0}}
        \frac{\Pi_{k,i}\nabla f(X_k)}{[b_k(a_k)]_i}.
\end{aligned}
\end{equation}
The Moore--Penrose pseudoinverse leaves each zero-weight component
unchanged.

\begin{remark}
Muon orthogonalizes a momentum matrix \citep{jordan2024muon}.
To compare its momentum-free update with \eqref{eq:mdop-update},
fix a nonstationary iterate $X_k$ and let $\nabla f(X_k)=\sum_{i=1}^{r_k}\sigma_i u_i v_i^\top$ be the compact SVD of its gradient, with
$\sigma_1\ge\cdots\ge\sigma_{r_k}>0$. Then, the Muon update is $X_{k+1}=X_k-\eta_k\sum_{i=1}^{r_k}u_i v_i^\top$.

Denote the first $r_k$ subspaces of this decomposition be $\mathbb V_{k,i}:=\operatorname{span}\{u_i v_i^\top\}$ for any $i\in[r_k]$, and complete the decomposition using the remaining outer products
from full left and right singular vector bases. The gradient has zero
projection onto each remaining subspace. Therefore, under the assumptions
of Theorem~\ref{thm:mdop-descent}, \eqref{eq:mdop-update} becomes $X_{k+1}=X_k-\sum_{i=1}^{r_k}(\sigma_i/[b_k(a_k)]_i)\,u_i v_i^\top$. The two updates therefore have the same singular directions.
Their step magnitudes are close when
$\sigma_i/[b_k(a_k)]_i\approx\eta_k$ for every $i\in[r_k]$.

For $C_k=I_{s_k}+\theta_k(\mathbf 1\mathbf 1^\top-I_{s_k})$,
the weight on the $i$th singular direction is
\[
\begin{aligned}
    [b_k(a_k)]_i
    =2c_k\sigma_i+[d_k]_i+\beta_k\|a_k\|_\infty+c_k\theta_k\!\!\!\!\!\sum_{\ell\in[r_k],
    \ell\ne i}\!\!\!\!\sigma_\ell.
\end{aligned}
\]
The shared term $\beta_k\|a_k\|_\infty$ accounts for all subspaces,
including those with zero gradient projection. On each such subspace
$h>r_k$, we have $[a_k]_h=\theta_k\sum_{\ell=1}^{r_k}\sigma_\ell$.

Suppose $c_k>0$. The step magnitude on every positive singular mode
is approximately $1/(2c_k)$ when, for each $i\in[r_k]$, $[d_k]_i+\beta_k\|a_k\|_\infty\ll 2c_k\sigma_i$ and $\theta_k\sum_{{\ell\in[r_k],\ell\ne i}}\sigma_\ell\ll 2\sigma_i$. In this regime, momentum-free Muon with $\eta_k=1/(2c_k)$
approximates \eqref{eq:mdop-update}. Since $\|a_k\|_\infty\ge2\sigma_1$,
the first condition requires $\beta_k/c_k\ll\sigma_{r_k}/\sigma_1$.
The second condition, applied to the smallest positive singular value,
requires $\theta_k(r_k-1)\ll2$.
\end{remark}

The following theorem bounds the number of iterations needed to reach a prescribed accuracy.

\begin{theorem}\label{thm:mdop-descent}
Suppose that Assumption~\ref{asp:basic-regularity} holds.
Let $\Omega\subseteq\mathbb V$ be compact and convex, and let
$X_0\in\operatorname{int}\Omega$ satisfy
\begin{equation}\label{eq:mdop-boundary}
    f(X)\ge f(X_0)\qquad\forall X\in\partial\Omega.
\end{equation}
At each iteration $k$, suppose that
Assumption~\ref{asp:mdop-regularity} holds for the chosen
decomposition and a diagonal operator envelope with respect to it,
and that $C_k$ satisfies~\eqref{eq:mdop-coupling}
on $\Omega$ for that decomposition.
Then every update segment of~\eqref{eq:mdop-update} lies in
$\operatorname{int}\Omega$. Let
$\Delta_\Omega:=f(X_0)-\min_{X\in\Omega}f(X)$. For every
$\epsilon>0$, the hitting time $T_\epsilon:=\inf\{k\ge0\!:\!
        \|\nabla \!f(X_k)\|_{\mathsf P_k^\dagger}\!\le\!\epsilon\}$
satisfies
\begin{equation}\label{eq:mdop-rate}
    T_\epsilon
    \le\left\lceil\frac{2\Delta_\Omega}{\epsilon^2}\right\rceil,
\end{equation}
where the residual is zero at a stationary iterate.
\end{theorem}

\section{Numerical Experiments}\label{sec:illustration}

We test the predicted damping threshold on controlled problems
(Section~\ref{sec:exp-scalar}) and for sign descent and Muon on a neural network (Section~\ref{sec:exp-cifar}), then examine curvature across singular directions and weight matrices in language-model pretraining (Section~\ref{sec:exp-lm}).

\subsection{Stationary Curvature in the Scalar Rule}\label{sec:exp-scalar}
We mainly test if the stationary curvature
$\Gamma_\Omega$ sets the damping needed for perturbations of a stationary
point to decay. 
We use three problems with different curvature scales: matrix
factorization, regularized softmax regression on handwritten digits
\citep{alpaydin1998optdigits}, and Gaussian denoising.
For $H_\Omega>0$, the update in \eqref{eq:scalar-step} can be rewritten as
\begin{equation}\label{eq:damped-normalized-step}
x^+=x-\eta\,\frac{\nabla f(x)}{\tau+\|\nabla f(x)\|},
    \ \ \ \ \
    \eta=\frac{1}{H_\Omega},\ \ \ \ \
    \tau=\frac{\Gamma_\Omega}{H_\Omega}.
\end{equation}
The damping $\tau$ separates two regimes. For
$\|\nabla f(x)\|\gg\tau$, the update is nearly a normalized step of
length $\eta$; for $\|\nabla f(x)\|\ll\tau$, it is nearly GD with step
size $\eta/\tau=1/\Gamma_\Omega$. Without damping ($\tau=0$), the step
length stays $\eta$ however small the gradient is, so the iterates
cannot converge to a stationary point.

To test how much damping is needed, we vary $\eta>0$ and $\tau\ge0$
freely, so that $\tau/\eta$ plays the role of $\Gamma_\Omega$.
Near a stationary point $x_*$, where $\|\nabla f(x)\|\ll\tau$, the
update is nearly GD with step size $\eta/\tau$. With
$\lambda_{\max}(\nabla^2 \!f(x_*))\!>\!0$ and
\begin{equation}\label{eq:relative-damping}
    r:=\frac{\tau/\eta}{\lambda_{\max}(\nabla^2 f(x_*))/2},
\end{equation}
each step multiplies the error $x-x_*$ along the top Hessian
eigenvector by $1-2/r$, so it shrinks for $r>1$ and grows for $r<1$.
Thus $r$ measures the damping $\tau/\eta$ against the minimum
$\lambda_{\max}(\nabla^2 f(x_*))/2$ needed at $x_*$. It places problems with different
curvature scales and different step lengths on one axis, with the
boundary at $r=1$, the GD stability limit $\eta/\tau=2/\lambda_{\max}(\nabla^2 f(x_*))$
behind the \emph{Edge of Stability} \citep{cohen2021edge}.
The rule \eqref{eq:scalar-step} has $\tau/\eta=\Gamma_\Omega$, and
$\Gamma_\Omega\ge\lambda_{\max}(\nabla^2 f(x_*))$ whenever $x_*\in\Omega$, and in our three examples, $\Gamma_\Omega=\lambda_{\max}(\nabla^2 f(x_*))$.

\begin{figure*}[!t]
    \centering
    \captionsetup{skip=2pt}

    \includegraphics[width=\textwidth,height=0.3\textheight,keepaspectratio]
        {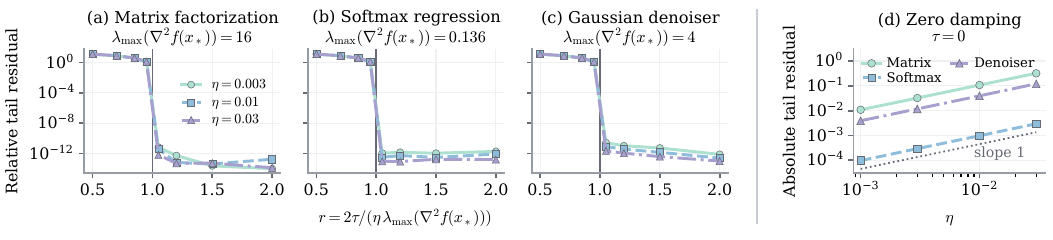}
    \caption{Damped normalized steps \eqref{eq:damped-normalized-step}
    near three stationary reference points.
    Panels (a)--(c) show the largest gradient norm in the final $10\%$
    of the run, divided by its initial value, against $r$. The vertical
    line marks $r=1$.
    Panel (d) shows the absolute tail gradient norm at
    $\tau=0$ as the step length $\eta$ varies.}
    \label{fig:scalar-damping}

    \par\smallskip

    \includegraphics[width=\textwidth,height=0.3\textheight,keepaspectratio]
        {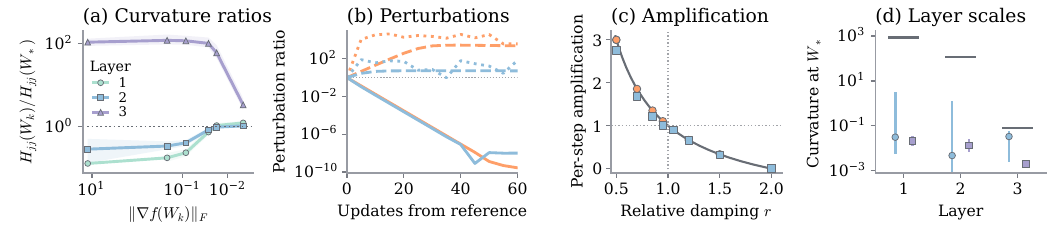}
    \caption{CIFAR-10 MLP diagnostics. (a) Median ratio
    $[\nabla^2 f(W_k)]_{jj}/[\nabla^2 f(W_*)]_{jj}$ along the reference
    run. (b) Relative top-mode
    perturbation for sign descent (orange, $\eta=3\times10^{-4}$) and the
    exact polar update (blue, $\eta=3\times10^{-2}$) at $\tau=0$ (dotted),
    $r=0.85$ (dashed), and $r=1.2$ (solid). (c) Measured amplification for
    damped sign descent (circles) and exact damped Muon (squares); gray:
    $|1-2/r|$. (d) Block maxima $d_\ell$ (bars), and median and
    $10$th--$90$th percentiles of the curvature at $W_*$ along gradient
    singular directions (circles) and coordinates (squares).}
    \label{fig:cifar-local-stability}
\end{figure*}

For each example, we perturb a reference minimizer $x_*$ along its top
Hessian eigenvector and, for several step lengths $\eta$ (the role of
$1/H_\Omega$), set $\tau=r\eta\lambda_{\max}(\nabla^2 f(x_*))/2$ on a common grid of $r$.
Figure~\ref{fig:scalar-damping} shows the following effects.

$\bullet$ \textbf{The boundary is at $r=1$.} Across all problems and tested $\eta$, the relative tail
residual stays of order one just below $r=1$ and drops by many orders
of magnitude just above it (panels (a)--(c)). The damping needed for
local convergence is thus set by the stationary curvature alone and
does not depend on $\eta$.

$\bullet$ \textbf{Residuals scale with $\eta$ at zero damping.} At $\tau=0$, the tail gradient norm grows linearly with
$\eta$ (panel (d)). The stationary term $\Gamma_\Omega$, i.e., the damping
$\tau=\Gamma_\Omega/H_\Omega$, is therefore essential: it lets the step
shrink with the gradient, and without it the error stalls at a level
proportional to $\eta$.

\subsection{Local Stability and Diagonal Curvature}\label{sec:exp-cifar}
We test whether the damping boundary carries over to sign descent and Muon on a
neural network, and how much the stationary curvature varies across
layers and directions. We use a tanh MLP on a fixed subset of $5000$
CIFAR-10 images \citep{krizhevsky2009learning} with full-batch
gradients. 
For a vector gradient $g$ and a matrix gradient
$G=\sum_i\sigma_iu_iv_i^\top$, we damp the momentum-free sign and Muon
updates by $\tau\ge0$:
\[
    x_i^+=x_i-\eta\,\frac{g_i}{|g_i|+\tau},
    \quad
    X^+=X-\eta\sum_{\sigma_i>0}\frac{\sigma_i}{\sigma_i+\tau}\,u_iv_i^\top.
\]
At $\tau=0$, these are sign descent and the exact polar update of Muon;
for $\tau>0$, the vector update is Adam with zero moment coefficients
and $\epsilon_{\rm Adam}=\tau$ \citep{kingma2015adam}. Small components
take gradient steps of size about $\eta/\tau$, so $\tau/\eta$ acts as a
stationary curvature shared by all directions, whereas the diagonal
update~\eqref{eq:diag-unit-method} uses one per coordinate.
Near a stationary point $W_*$, both damped updates are thus nearly GD
with step size $\eta/\tau$. With
$r=2\tau/(\eta\lambda_{\max}(\nabla^2 f(W_*)))$, the error along the top
Hessian eigenvector is multiplied by $1-2/r$ per step. We perturb a
near-stationary $W_*$ along this eigenvector and run the updates without
momentum;
Figure~\ref{fig:cifar-local-stability} shows the following effects.


$\bullet$ \textbf{The boundary is again at $r=1$.} The perturbation grows
for $r<1$ and shrinks for $r>1$, following $|1-2/r|$; without damping,
it does not decay (panels (b) and (c)).

$\bullet$ \textbf{Curvature reaches its stationary value only near $W_*$.}
The last-layer diagonal Hessian remains about $100$ times its value at $W_*$ until $\|\nabla f\|_F<10^{-2}$ (panel (a)).

$\bullet$ \textbf{Stationary curvatures differ by orders of magnitude.} The
layer blocks of $\mathsf H_*=\nabla^2 f(W_*)$ have top eigenvalues
$d_\ell=850.6$, $117.7$, and $0.08$, and most directions in the first
two layers are far flatter (panel (d)). With
$\mathsf D_{\rm blk}=\sum_\ell d_\ell\Pi_\ell$, where $\Pi_\ell$ projects
onto layer $\ell$, the smallest $\rho_{\rm blk}$ with
$\mathsf H_*\preceq\rho_{\rm blk}\mathsf D_{\rm blk}$ is about $2.27$,
while a shared damping must cover
$\lambda_{\max}(\mathsf H_*)\approx10^4d_3$.

\subsection{Language-Model Pretraining}\label{sec:exp-lm}

We examine the curvature structure of
language-model pretraining at two levels: along the singular
directions of the gradient and its momentum estimates,
and across weight matrices. We train GPT models with $124$M
and $30$M parameters on FineWeb-Edu~\citep{penedo2024fineweb},
using Muon with Nesterov momentum $\mu=0.95$ and peak learning
rate $\eta$ on the hidden matrices
$W_\ell\in\mathbb R^{m_\ell\times n_\ell}$
(Appendix~\ref{app:exp-lm}).
The block curvature $d_\ell$ and the coupling factor
$\rho_{\rm blk}$ are defined as in Section~\ref{sec:exp-cifar}
and estimated at the endpoint $W_*$ of a reference Muon run;
$\mathsf H$ denotes the Hessian with respect to the hidden
matrices and $\mathsf H_{\ell\ell}$ its diagonal block for
$W_\ell$, both evaluated at $W_*$ unless stated otherwise.

\begin{figure}[!b]
    \centering
    \includegraphics[width=\columnwidth]{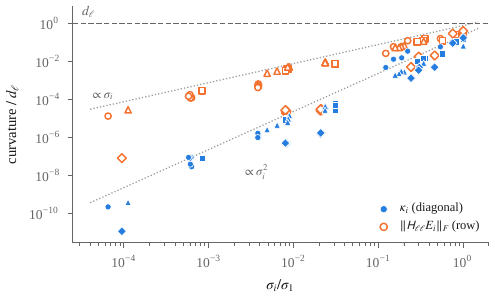}
    \caption{Curvature along the singular directions
    $E_i=u_iv_i^\top$ of the Nesterov input at the endpoint
    $W_*$ of the reference run ($124$M, $\eta=0.01$) for
    \texttt{h.1.attn.c\_attn} ($\circ$),
    \texttt{h.6.attn.c\_attn} ($\square$),
    \texttt{h.6.mlp.c\_fc} ($\triangle$), and
    \texttt{h.11.mlp.c\_proj} ($\diamond$).
    The directional curvature $\kappa_i$ and row norm
    $\|\mathsf H_{\ell\ell}E_i\|_F$, normalized by the
    block curvature $d_\ell$ (dashed), are plotted against
    $\sigma_i/\sigma_1$.
    Dotted guides have slopes $1$ and $2$.}
    \label{fig:lm}
\end{figure}

$\bullet$ \textbf{Curvature scaling along the update directions.}
At three checkpoints of a $124$M Muon run, we probe four
matrices along the singular directions $E_i=u_iv_i^\top$
of the gradient, momentum, and Nesterov input.
Across these directions, the row norm
$\|\mathsf H_{\ell\ell}E_i\|_F$ scales approximately
as $\sigma_i$, while the directional curvature
$\kappa_i=\langle E_i,\mathsf H_{\ell\ell}E_i\rangle$
scales approximately as $\sigma_i^2$ (Figure~\ref{fig:lm}).
We conjecture that the corresponding curvature envelope
weights, including coupling, also scale approximately
as $\sigma_i$, so that the curvature-preconditioned
step magnitudes $\sigma_i/[b_k(a_k)]_i$ in
Section~\ref{sec:mdop-separation} are approximately uniform,
as in Muon.
This scaling is observed across directions; along fixed
strong directions, curvature decreases much less than
the projected gradient magnitude between two checkpoints
(Appendix~\ref{app:lm-curv}).

$\bullet$ \textbf{Blockwise curvature heterogeneity.}
At the reference points, $d_\ell$ spans about three orders
of magnitude across the hidden matrices
(Table~\ref{tab:lm-calib}).
As in Section~\ref{sec:exp-cifar}, we compare the block
curvature bound $\rho_{\rm blk}\mathsf D_{\rm blk}$ with
the isotropic bound $\lambda_{\max}(\mathsf H)\mathsf I$.
Based on our curvature estimates, the median weight of the
block bound is smaller than that of the isotropic bound
by a factor of about $6$--$13$.
The gain comes from redistributing the curvature weights
across matrices rather than uniformly reducing them.
Moreover, permuting the $d_\ell$ among matrices of the
same shape factor increases the estimated coupling factor
by $18$--$30$ times, highlighting the importance of
matching the block geometry to the curvature.

These observations support the curvature-based perspective
of Section~\ref{sec:mdop-separation}. Directional curvature may help explain Muon's spectral normalization through its relation to the singular values of the update input, while blockwise heterogeneity motivates nonuniform curvature bounds
across weight matrices. Further experiments on damping choices and
training stability appear in Appendix~\ref{app:lm-damping}.

\bibliography{aaai_workshop_refs}
\appendix
\section{Related Work}\label{app:related-work}

\paragraph{Generalized smoothness.}
\citet{zhang2020clipping} observed that the local smoothness of
neural-network losses grows with the gradient norm and proposed
$(L_0,L_1)$-smoothness, $\|\nabla^2 f(x)\|\le L_0+L_1\|\nabla f(x)\|$,
to explain why gradient clipping accelerates training.
\citet{li2023generalized} allow a general nondecreasing function of the
gradient norm. \citet{chen2023generalized} introduce
$\alpha$-symmetric generalized smoothness and establish an
$O(\epsilon^{-2})$ iteration bound for normalized gradient descent. For nonconvex objectives, gradient methods with steps
adapted to $(L_0,L_1)$ attain $O(L_0\Delta/\epsilon^2+L_1\Delta/\epsilon)$
iteration bounds \citep{vankov2025optimizing}, and \citet{gorbunov2025methods}
analyze clipping, acceleration, and adaptive steps in the convex case.
These analyses take generalized smoothness as an assumption. We derive it on compact sets from
piecewise regularity, identify the intercept with the stationary
curvature $\Gamma_\Omega$, and express the slope through Hessian
Lipschitz constants and an error bound. The iteration bound of our
scalar rule has the same form with $L_0=\Gamma_\Omega$. Coordinatewise
relaxed smoothness also appears in the analysis of generalized signSGD
\citep{crawshaw2022signsgd}. Our diagonal and subspace bounds separate
stationary and excess curvature for each coordinate or subspace.

\paragraph{Sign-based and adaptive methods.}
signSGD takes equal-magnitude steps along all nonzero gradient
coordinates \citep{bernstein2018signsgd}. Adam \citep{kingma2015adam}
is closely related to sign descent: its update direction follows the
sign of the gradient estimate \citep{balles2018dissecting}, and with
large batches it behaves like sign descent with momentum
\citep{kunstner2023noise}. AdaGrad \citep{duchi2011adaptive} and Adam
build their scaling from observed gradients, whereas our curvature
bounds specify what a diagonal scaling must control along a step. In
this view, the offset $\epsilon$ of Adam, usually treated as a numerical
safeguard, plays the role of a stationary curvature: with both moment
coefficients set to zero, Adam is damped sign descent with
$\tau=\epsilon$.

\paragraph{Matrix optimizers.}
Muon orthogonalizes the momentum of each weight matrix with
Newton--Schulz iterations \citep{jordan2024muon} and scales to large
language models \citep{liu2025muon}. Without momentum, the update
directions of sign descent and Muon are steepest-descent directions
under the $\ell_\infty$ and spectral norms, and Muon coincides with
Shampoo \citep{gupta2018shampoo} without preconditioner accumulation
\citep{bernstein2024old}. This view leads to methods based on linear
minimization oracles over norm balls \citep{pethick2025training}, and
Gluon adapts the radius of each layer under a layerwise
$(L_0,L_1)$-smoothness model \citep{riabinin2025gluon}. Because such
oracles are invariant to rescaling the gradient, their spectral map
depends only on ratios of singular values. Our subspace bounds instead
give each singular mode its own weight, so that large modes take
Muon-like steps and small modes take gradient steps. The two views
coincide only in the limits of zero stationary curvature or zero
excess. \citet{lau2025polargrad} study polar-decomposition-based
optimizers from a unified preconditioning perspective. Concurrent works
smooth the polar map of Muon, for example as $G(G^\top G+\epsilon I)^{-1/2}$,
to obtain well-posed continuous-time flows
\citep{mustafi2026move,liu2026smoothed}. Our damped Muon uses the
filter $\sigma/(\sigma+\tau)$ and ties $\tau$ to the stationary
curvature.

\paragraph{Diagonal preconditioning and stability.}
Optimal diagonal preconditioning of a fixed matrix minimizes its
condition number \citep{qu2025diagonal}. Our minimum-norm envelope
instead minimizes the size of a diagonal two-sided bound on a Hessian
that may be indefinite and vary with the iterate. The damping boundary
in Section~\ref{sec:illustration} is the stability limit $2/\lambda_{\max}$
of gradient descent, which also underlies the edge of stability
\citep{cohen2021edge}.

\section{Proofs of the Main Results}\label{app:proofs}
In this part, we provide the proofs of the main results.

\subsection{Preliminary Results}
Below, we establish two lemmas that will be used repeatedly throughout the proofs.

The next lemma shows that the gradient is Lipschitz along each line
segment and gives an integral formula for its change in terms of the
piecewise Hessian.

\begin{lemma}\label{lem:segment}
Suppose that $f\in C^1(\mathbb R^n)$ satisfies
Assumption~\ref{asp:basic-regularity}. Fix any $u,v\in\mathbb R^n$. For each $t\in[0,1]$, define
\begin{equation}\label{eq:segment-def}
x(t):=u+t(v-u),\qquad g(t):=\nabla f(x(t)).
\end{equation}
Then the function $g$ is Lipschitz continuous on $[0,1]$. Moreover, there exists
a measurable map $j:[0,1]\to[m]$ such that $x(t)\in\mathcal C_{j(t)}$
for every $t\in[0,1]$ and
\begin{equation}\label{eq:segment-derivative}
    g'(t)=\nabla^2 f_{j(t)}(x(t))(v-u)
    \qquad \text{for a.e. } t\in[0,1].
\end{equation}
Consequently, for all $0\le a\le b\le1$,
\begin{equation}\label{eq:segment-integral}
    g(b)-g(a)
    =\int_a^b \nabla^2 f_{j(t)}(x(t))(v-u)\,\mathrm{d}t.
\end{equation}
\end{lemma}

\begin{proof}
Fix $j\in[m]$. Since $f=f_j$ on $\mathcal C_j$, we have
$\nabla f=\nabla f_j$ on $\operatorname{int}\mathcal C_j$.
By continuity of both gradients and the fact that
$\mathcal C_j=\overline{\operatorname{int}\mathcal C_j}$,
this equality holds throughout $\mathcal C_j$.

For each $t\in[0,1]$, let
$\mathcal I(t):=\{j\in[m]:x(t)\in\mathcal C_j\}$, and define
\[
    M:=\max_{\substack{t\in[0,1]\\ j\in\mathcal I(t)}}
    \|\nabla^2 f_j(x(t))(v-u)\|.
\]
For each $j\in[m]$, the set
$T_j:=\{t\in[0,1]:x(t)\in\mathcal C_j\}$ is compact, and
$t\mapsto\nabla^2 f_j(x(t))(v-u)$ is continuous on $T_j$.
Since there are finitely many pieces, $M$ is finite.

Fix any $t\in[0,1]$. The set
$\bigcup_{j\notin\mathcal I(t)}\mathcal C_j$ is closed and does not
contain $x(t)$. Hence, by continuity of $x$, we have
$\mathcal I(t+s)\subseteq\mathcal I(t)$ for all sufficiently small
$|s|$ with $t+s\in[0,1]$. For any such $s$ and any
$j\in\mathcal I(t+s)$, both $x(t)$ and $x(t+s)$ belong to
$\mathcal C_j$. Since $\nabla f=\nabla f_j$ on $\mathcal C_j$
and $\nabla f_j$ is differentiable at $x(t)$, we obtain
\begin{align}\label{eq:segment-taylor}
    g(t+s)-g(t)
    &=\nabla f_j(x(t+s))-\nabla f_j(x(t))\notag\\
    &=s\nabla^2 f_j(x(t))(v-u)+o(|s|).
\end{align}
For fixed $t$, the remainder is uniform in $j$ because
$\mathcal I(t)$ is finite. It follows that
\begin{equation}\label{eq:segment-slope}
    \limsup_{s\downarrow0}
    \frac{\|g(t+s)-g(t)\|}{s}\le M
    \qquad \forall t\in[0,1).
\end{equation}

Fix any $0\le a<b\le1$ and $\epsilon>0$. Since $g$ is continuous
and the inequality below holds at $r=a$, there exists a largest
$r\in[a,b]$ such that
\[
    \|g(r)-g(a)\|\le(M+\epsilon)(r-a).
\]
If $r<b$, then \eqref{eq:segment-slope} gives
$\|g(r+s)-g(r)\|\le(M+\epsilon)s$ for all sufficiently small
$s>0$. The triangle inequality then yields
\[
    \|g(r+s)-g(a)\|\le(M+\epsilon)(r+s-a),
\]
contradicting the maximality of $r$. Thus $r=b$.
Letting $\epsilon\downarrow0$ gives
$\|g(b)-g(a)\|\le M(b-a)$. Hence $g$ is Lipschitz continuous
on $[0,1]$.

Now let $j(t):=\min\mathcal I(t)$ for each $t\in[0,1]$. This map
is measurable since, for each $i\in[m]$,
\[
    \{t:j(t)=i\}=T_i\setminus\bigcup_{k<i}T_k,
\]
and each $T_k$ is closed. Moreover, we have $x(t)\in\mathcal C_{j(t)}$
for every $t\in[0,1]$.

Since $g$ is Lipschitz continuous, it is differentiable almost
everywhere on $(0,1)$. Each $T_i$ has at most countably many isolated
points. Thus, for almost every $t\in(0,1)$, $g$ is differentiable
at $t$ and $t$ is an accumulation point of $T_{j(t)}$. Fix any such
$t$ and set $i:=j(t)$. Choose a sequence $t_\ell\in T_i\setminus\{t\}$
converging to $t$. Applying \eqref{eq:segment-taylor} with
$s=t_\ell-t$ and $j=i$ gives
\[
    g'(t)
    =\lim_{\ell\to\infty}\frac{g(t_\ell)-g(t)}{t_\ell-t}
    =\nabla^2 f_i(x(t))(v-u).
\]
This proves \eqref{eq:segment-derivative}. Finally, $g$ is absolutely
continuous on $[0,1]$, so integrating \eqref{eq:segment-derivative}
over $[a,b]$ yields \eqref{eq:segment-integral}.
\end{proof}

Lemma~\ref{lem:segment} also applies to matrix variables under
vectorization. The next lemma bounds a bilinear form in terms of a two-sided bound
on its defining matrix.

\begin{lemma}\label{lem:bilinear}
Let $H\in\mathbb S^n$ and let $B\in\mathbb S^n$ be positive semidefinite such that $-B\preceq H\preceq B$. Then, for all $w,h\in\mathbb R^n$,
\begin{align}\label{eq:bilinear-estimate}
    |w^\top Hh|\le \|w\|_B\|h\|_B.
\end{align}
\end{lemma}
\begin{proof}
For any $\delta>0$, define $B_\delta:=B+\delta I$. Since $-B_\delta\preceq H\preceq B_\delta$ and $B_\delta\succ0$, we have
\begin{align*}
    -I\preceq B_\delta^{-1/2}HB_\delta^{-1/2}\preceq I.
\end{align*}
It follows that $\|B_\delta^{-1/2}HB_\delta^{-1/2}\|\le1$. Hence, by the Cauchy--Schwarz inequality,
\begin{align*}
    |w^\top Hh|
    &=\big|w^\top B_\delta^{1/2}
       (B_\delta^{-1/2}HB_\delta^{-1/2})B_\delta^{1/2}h\big|\\
    &\le \|B_\delta^{1/2}w\|\,\|B_\delta^{1/2}h\|\\
    &=\|w\|_{B_\delta}\|h\|_{B_\delta}.
\end{align*}
Letting $\delta\downarrow0$ proves~\eqref{eq:bilinear-estimate}.
\end{proof}
By vectorization, Lemma~\ref{lem:bilinear} also holds for self-adjoint operators on $\mathbb V$, with the trace inner product and the seminorms defined in Section~\ref{sec:mdop-separation}.

\subsection{Proofs of the Main Results in Section~\ref{sec:scalar}}

\subsubsection{Proof of Lemma~\ref{lem:compact-stationary-projections}}
\begin{proof}
Fix $j\in[m]$. Since $\mathcal C_j$ is closed and $\nabla f$ is continuous, $\mathcal S_j$ is closed and $\Omega_j$ is compact. If $\mathcal S_j\ne\varnothing$, a nearest point in $\mathcal S_j$ exists for every $x\in\Omega_j$, since any minimizing sequence is bounded and has a subsequence converging in $\mathcal S_j$. Now suppose that $\mathcal P_j(\Omega)\ne\varnothing$. Fix $\bar z\in\mathcal S_j$. For any $z\in\mathcal P_j(\Omega)$, there exists $x\in\Omega_j$ such that $\|x-z\|=\operatorname{dist}(x,\mathcal S_j)$. Hence,
\begin{align*}
    \|z\|&\le\|x\|+\operatorname{dist}(x,\mathcal S_j)\le \|x\|+\|x-\bar z\|\\
    &\le 2\max_{y\in\Omega_j}\{\|y\|+\|\bar z\|\}.
\end{align*}
Thus $\mathcal P_j(\Omega)$ is bounded. To show that it is closed,
let $\{z_\ell\}\subseteq\mathcal P_j(\Omega)$ be a sequence converging
to some $z$. For each $\ell$, choose $x_\ell\in\Omega_j$ such that
$\|x_\ell-z_\ell\|=\operatorname{dist}(x_\ell,\mathcal S_j)$.
Since $\Omega_j$ is compact, we may assume, by passing to a subsequence
if necessary, that $x_\ell\to x$ for some $x\in\Omega_j$.
Moreover, since $z_\ell\in\mathcal S_j$ for all $\ell$ and
$\mathcal S_j$ is closed, we have $z\in\mathcal S_j$.
By continuity of the norm and the distance function, one has
\begin{align*}
    \|x-z\|&=\lim_{\ell\to\infty}\|x_\ell-z_\ell\|=\lim_{\ell\to\infty}\operatorname{dist}(x_\ell,\mathcal S_j)\\
    &=\operatorname{dist}(x,\mathcal S_j).
\end{align*}
Hence $z\in\mathcal P_j(\Omega)$, proving compactness. The finiteness of $\Gamma_\Omega$ follows from continuity of the piecewise Hessians and finiteness of $m$.
\end{proof}

\subsubsection{Proof of Proposition~\ref{prop:scalar-separation}}
\begin{proof}
Since each $\Omega_j$ is compact and $\nabla^2 f_j$ is continuous on
$\Omega_j$, the Hessians are uniformly bounded over the finitely many
pieces on $\Omega$. Moreover, $\Gamma_\Omega<\infty$ by
Lemma~\ref{lem:compact-stationary-projections}. It then follows from
\eqref{eq:scalar-omega} that $\omega_\Omega$ is finite and nonnegative.
It is also nondecreasing, since the set in the supremum expands as
$t$ increases. Finally, every stationary point $z\in\Omega_j$ belongs
to $\mathcal P_j(\Omega)$ and hence satisfies
$\|\nabla^2 f_j(z)\|\le\Gamma_\Omega$. Thus $\omega_\Omega(0)=0$.

We next show that $\omega_\Omega(t)\to0$ as $t\downarrow0$.
Suppose otherwise. Then there exist $\epsilon>0$ and a sequence
$t_k\downarrow0$ such that $\omega_\Omega(t_k)>\epsilon$ for all $k$.
It follows from \eqref{eq:scalar-omega} that, for each $k$, there
exist $j_k\in[m]$ and $x_k\in\Omega_{j_k}$ satisfying
\[
    \|\nabla f(x_k)\|\le t_k
    \quad\text{and}\quad
    \|\nabla^2 f_{j_k}(x_k)\|>\Gamma_\Omega+\epsilon.
\]
Since $m$ is finite and each $\Omega_j$ is compact, we may assume,
by passing to a subsequence if necessary, that $j_k=j$ for all $k$
and $x_k\to z$ for some $z\in\Omega_j$. By continuity of $\nabla f$,
we have $\nabla f(z)=0$, and hence $z\in\mathcal P_j(\Omega)$.
It then follows from the definition of $\Gamma_\Omega$ and continuity
of $\nabla^2 f_j$ that
\[
    \Gamma_\Omega
    \ge \|\nabla^2 f_j(z)\|
    = \lim_{k\to\infty}\|\nabla^2 f_j(x_k)\|
    \ge \Gamma_\Omega+\epsilon,
\]
a contradiction. Thus $\omega_\Omega(t)\to0$ as $t\downarrow0$.
Finally, for any $j\in[m]$ and $x\in\Omega_j$, taking
$t=\|\nabla f(x)\|$ in \eqref{eq:scalar-omega} yields
\eqref{eq:qualitative-curvature-bound}.
\end{proof}

\subsubsection{Proof of Theorem~\ref{thm:scalar-segment}}
\begin{proof}
Let $x(t)$ and $g(t)$ be defined in \eqref{eq:segment-def}, and let $j(t)$
be the index given by Lemma~\ref{lem:segment}. By convexity of $\Omega$,
$x(t)\in\Omega$ for all $t\in[0,1]$. Since $x(t)\in\mathcal C_{j(t)}$,
we have $x(t)\in\Omega_{j(t)}$. It then follows from
\eqref{eq:qualitative-curvature-bound}, the definition of $G_{u,v}$,
and the monotonicity of $\omega_\Omega$ that
\begin{align*}
    \|\nabla^2 f_{j(t)}(x(t))\|
    &\le \Gamma_\Omega+\omega_\Omega(\|g(t)\|)\\
    &\le \Gamma_\Omega+\omega_\Omega(G_{u,v}).
\end{align*}
Applying \eqref{eq:segment-integral} with $a=0$ and $b=1$ yields
\begin{align*}
    \|\nabla f(v)-\nabla f(u)\|
    &=\|g(1)-g(0)\|\\
    &\le \int_0^1 \|\nabla^2 f_{j(t)}(x(t))\|\,\|v-u\|\,\mathrm{d}t\\
    &\le [\Gamma_\Omega+\omega_\Omega(G_{u,v})]\|v-u\|,
\end{align*}
which proves \eqref{eq:qualitative-gradient-bound}.
\end{proof}

\subsubsection{Proof of Proposition \ref{prop:gradient-excess-curvature-modulus}}

\begin{proof}
Fix $j\in[m]$ with $\Omega_j\neq\varnothing$. Suppose first that
$\mathcal S_j\neq\varnothing$. By
Lemma~\ref{lem:compact-stationary-projections},
$\Lambda_j=\Omega_j\cup\mathcal P_j(\Omega)$ is compact, so
$H_j(\Omega)=M_j(\Lambda_j)/\kappa_j(\Omega)<\infty$.
For any $x\in\Omega_j$, let $z$ be a nearest point to $x$ in
$\mathcal S_j$. Since $z\in\mathcal P_j(\Omega)$, we have
$\|\nabla^2 f_j(z)\|\le\Gamma_\Omega$. Hence,
by Assumption~\ref{asp:nonconvex-piecewise-hessian},
\begin{align*}
    (\|\nabla^2 f_j(x)\|-\Gamma_\Omega)_+
    &\le \|\nabla^2 f_j(x)-\nabla^2 f_j(z)\|\\
    &\le M_j(\Lambda_j)\operatorname{dist}(x,\mathcal S_j)\\
    &\le H_j(\Omega)\|\nabla f(x)\|.
\end{align*}

Suppose now that $\mathcal S_j=\varnothing$. Since $\nabla f$ is
continuous and nonzero on the compact set $\Omega_j$, we have
$\min_{y\in\Omega_j}\|\nabla f(y)\|>0$. Moreover, $\nabla^2 f_j$
is bounded on $\Omega_j$. Thus $H_j(\Omega)<\infty$, and its
definition gives, for every $x\in\Omega_j$,
\begin{align*}
    (\|\nabla^2 f_j(x)\|-\Gamma_\Omega)_+
    &\le \max_{y\in\Omega_j}
         (\|\nabla^2 f_j(y)\|-\Gamma_\Omega)_+\\
    &= H_j(\Omega)\min_{y\in\Omega_j}\|\nabla f(y)\|\\
    &\le H_j(\Omega)\|\nabla f(x)\|.
\end{align*}

Since there are finitely many pieces, $H_\Omega<\infty$.
For any $t\ge0$, taking the supremum over all $j\in[m]$ and
$x\in\Omega_j$ with $\|\nabla f(x)\|\le t$ yields
$\omega_\Omega(t)\le H_\Omega t$.
\end{proof}

\subsubsection{Proof of Theorem~\ref{thm:scalar-descent}}
\begin{proof}
We prove this theorem by induction. If $\nabla f(x_0)=0$, the claims are immediate. Suppose that
$x_k\in\operatorname{int}\Omega$, $f(x_k)\le f(x_0)$, and
$g_k:=\nabla f(x_k)\ne0$.

\smallskip
\noindent\emph{Step 1. Curvature bound along the trial segment.}
By Proposition~\ref{prop:scalar-separation},
\eqref{eq:qualitative-curvature-bound} holds. Applying
Proposition~\ref{prop:gradient-excess-curvature-modulus} gives that for all $j\in[m]$ and $x\in\Omega_j$,
\begin{equation}\label{eq:scalar-descent-hess}
    \|\nabla^2 f_j(x)\|
    \le \Gamma_\Omega+H_\Omega\|\nabla f(x)\|.
\end{equation}
Let $L_k:=\Gamma_\Omega+H_\Omega\|g_k\|$. If $L_k=0$, then
$\Gamma_\Omega=H_\Omega=0$. It follows from
\eqref{eq:scalar-descent-hess} and Lemma~\ref{lem:segment} that
$\nabla f$ is constant on $\Omega$, and hence $f$ is affine there.
Since $x_0\in\operatorname{int}\Omega$, a nonconstant affine function
would take a value strictly below $f(x_0)$ on $\partial\Omega$,
contrary to~\eqref{eq:workshop-boundary}. Thus $f$ is constant on
$\Omega$, contradicting $g_k\ne0$. Hence $L_k>0$.

Let $q_k:=H_\Omega\|g_k\|/L_k\in[0,1]$ and, for $t\in[0,1]$, define
\[
    y(t):=x_k-tg_k/L_k,\qquad
    A(t):=\Gamma_\Omega+H_\Omega\|\nabla f(y(t))\|.
\]
Let $\tau$ be the first $t\in[0,1]$ for which
$y(t)\notin\operatorname{int}\Omega$, with $\tau:=1$ if no such
$t$ exists. By continuity, $\tau>0$ and $y([0,\tau])\subseteq\Omega$.
For $0\le t\le\tau$, the integral formula~\eqref{eq:segment-integral}
in Lemma~\ref{lem:segment} and \eqref{eq:scalar-descent-hess} yield
\begin{equation}\label{eq:scalar-descent-grad}
    \|\nabla f(y(t))-g_k\|
    \le \frac{\|g_k\|}{L_k}\int_0^t A(r)\,\mathrm{d}r.
\end{equation}
Since $A(0)=L_k$, the triangle inequality gives
\[
    A(t)\le L_k+H_\Omega\|\nabla f(y(t))-g_k\|
         \le L_k+q_k\int_0^t A(r)\,\mathrm{d}r.
\]
Gr\"onwall's inequality therefore implies
\begin{equation}\label{eq:gradient-complexity-est1}
    A(t)\le L_k e^{q_k t}
    \qquad \forall 0\le t\le\tau.
\end{equation}

\smallskip
\noindent\emph{Step 2. Descent along the trial segment.}
For $0\le t\le\tau$, integrate the derivative of $f(y(r))$ and apply
Cauchy--Schwarz to the term involving $\nabla f(y(r))-g_k$. This gives
\begin{align}
    &f(y(t))-f(x_k) \notag\\
    &\le -\frac{t\|g_k\|^2}{L_k}
       +\frac{\|g_k\|}{L_k}\int_0^t
          \|\nabla f(y(r))-g_k\|\,\mathrm{d}r \notag\\
    &\le -\frac{t\|g_k\|^2}{L_k}
       +\frac{\|g_k\|^2}{L_k^2}
          \int_0^t(t-r)A(r)\,\mathrm{d}r,
          \label{eq:scalar-descent-objective}
\end{align}
where the last inequality follows from
\eqref{eq:scalar-descent-grad}, and a change in the order of integration.
For $z\in[0,1]$, let $J(z):=\int_0^1(1-u)e^{zu}\,\mathrm{d}u$.
Since $J$ is convex, $J(0)=1/2$, and $J(1)=e-2<3/4$, we have that for all $z\in[0,1]$,
\begin{equation}\label{eq:scalar-descent-J-bound}
    J(z)\le (1-z)J(0)+zJ(1)\le \frac12+\frac z4.
\end{equation}
It follows from \eqref{eq:gradient-complexity-est1} that
\begin{align}
\int_0^t(t-r)A(r)\,\mathrm{d}r
&\le L_k\int_0^t(t-r)e^{q_k r}\,\mathrm{d}r\notag\\
&=L_k t^2J(q_k t).\label{eq:scalar-descent-integral}
\end{align}
Substituting this bound into \eqref{eq:scalar-descent-objective} yields for all $0\le t\le\tau$,
\begin{equation}\label{eq:gradient-complexity-est2}
    f(y(t))-f(x_k)
    \le -\frac{t\|g_k\|^2}{L_k}(1-tJ(q_k t)).
\end{equation}

\smallskip
\noindent\emph{Step 3. The update segment lies in the interior of $\Omega$.}
By \eqref{eq:scalar-descent-J-bound}, $tJ(q_k t)\le3/4$ for
$0\le t\le1$. Hence \eqref{eq:gradient-complexity-est2} gives
$f(y(t))<f(x_k)\le f(x_0)$ for every $0<t\le\tau$.
If the segment met $\partial\Omega$, its first point of contact would be
$y(\tau)$, in contradiction with \eqref{eq:workshop-boundary}.
Thus $y([0,1])\subseteq\operatorname{int}\Omega$, and
\eqref{eq:gradient-complexity-est2} holds throughout $[0,1]$.
In particular, $x_{k+1}=y(1)$ by \eqref{eq:scalar-step}, and
$f(x_{k+1})<f(x_k)$. This proves by induction that every update
segment lies in $\operatorname{int}\Omega$.

\smallskip
\noindent\emph{Step 4. Iteration bound.}
By $q_k\in[0,1]$, we have $(2-q_k)(1+q_k)\ge2$. Hence
\eqref{eq:scalar-descent-J-bound} gives
\[
    1-J(q_k)\ge\frac12-\frac{q_k}{4}
       \ge\frac{1}{2(1+q_k)}.
\]
Taking $t=1$ in \eqref{eq:gradient-complexity-est2} and using
$L_k(1+q_k)=\Gamma_\Omega+2H_\Omega\|g_k\|$, we obtain
\begin{equation}\label{eq:gradient-complexity-est3}
    f(x_k)-f(x_{k+1})
    \ge \frac{\|g_k\|^2}{2(\Gamma_\Omega+2H_\Omega\|g_k\|)}.
\end{equation}
The function $r\mapsto r^2/(\Gamma_\Omega+2H_\Omega r)$ is
nondecreasing on $(0,\infty)$. For any $k<T_\epsilon$, we have
$\|g_k\|>\epsilon$. Therefore, the right-hand side of
\eqref{eq:gradient-complexity-est3} is at least
$\epsilon^2/[2(\Gamma_\Omega+2H_\Omega\epsilon)]$.
Since the total decrease is at most
$\Delta_\Omega=f(x_0)-\min_{x\in\Omega}f(x)$, summing over these
iterations gives
\[
    T_\epsilon
    \le \left\lceil
       2\Delta_\Omega\left(
          \frac{\Gamma_\Omega}{\epsilon^2}
          +\frac{2H_\Omega}{\epsilon}\right)
       \right\rceil,
\]
as claimed in \eqref{eq:scalar-rate}.
\end{proof}

\subsection{Proofs of the Main Results in Section~\ref{sec:diagonal-curvature}}

\subsubsection{Diagonal envelopes}

\begin{example}\label{ex:diagonal-envelope}

\begin{enumerate}
\item[(i)] \textit{Isotropic envelope.} $R(H):=\|H\| I$.

\item[(ii)] \textit{Absolute row-sum envelope.} $R(H):=\operatorname{Diag}(|H|\mathbf 1)$.

\item[(iii)] \textit{Minimum-norm envelope.}\\ $R(H):=\operatorname*{arg\,min}_{D\in\mathbb D_+^n}\{\|D\|_F^2 : -D\preceq H\preceq D\}$.
\end{enumerate}
\end{example}

We call $R$ \emph{diagonally exact} if
$R(\operatorname{Diag}(h))=\operatorname{Diag}(|h|)$ for all
$h\in\R^n$. Both (ii) and (iii) are diagonally exact and preserve individual curvature scales. 
The isotropic envelope in (i) assigns
the same value $\|h\|_\infty$ to every coordinate and thus fails
this property in general.
\begin{proof}
We verify that the three maps are diagonal envelopes and that the maps in (ii) and (iii) are diagonally exact.

(i) Since $H\in\mathbb S^n$, we have $-\|H\|I\preceq H\preceq\|H\|I$.
By definition, $R$ is continuous and $R(0)=0$.

(ii) For any $w\in\R^n$, using $2|w_iw_\ell|\le w_i^2+w_\ell^2$
and the symmetry of $H$, we obtain
\begin{align*}
    |w^\top Hw|
    &\le \frac12\sum_{i,\ell=1}^n |H_{i\ell}|(w_i^2+w_\ell^2)\\
    &= \sum_{i=1}^n w_i^2\sum_{\ell=1}^n |H_{i\ell}|
     = w^\top R(H)w.
\end{align*}
Hence $-R(H)\preceq H\preceq R(H)$. By definition, $R$ is continuous
and $R(0)=0$. For diagonal $H=\operatorname{Diag}(h)$, the absolute
row sums are $|h_i|$, so $R(H)=\operatorname{Diag}(|h|)$.
Thus $R$ is diagonally exact.

(iii) For any $H\in\mathbb S^n$, the feasible set is closed, convex, and
contains $\|H\|I$. Since $\|D\|_F^2$ is coercive and strictly convex,
the minimizer $R(H)$ exists and is unique. In particular, $R(0)=0$.

To prove continuity, let $H_\ell\to H$ and set $\delta_\ell:=\|H_\ell-H\|$.
Since $R(H)+\delta_\ell I$ is feasible for $H_\ell$, optimality gives
\begin{equation}\label{eq:diag-envelope-continuity}
    \|R(H_\ell)\|_F^2\le \|R(H)+\delta_\ell I\|_F^2.
\end{equation}
Thus $\{R(H_\ell)\}$ is bounded. By closedness of the constraints,
any accumulation point $\bar D$ is feasible for $H$. Passing to the
limit of the corresponding subsequence in
\eqref{eq:diag-envelope-continuity} gives
$\|\bar D\|_F^2\le\|R(H)\|_F^2$. By uniqueness, one has $\bar D=R(H)$.
Hence $R(H_\ell)\to R(H)$.

For any $H=\operatorname{Diag}(h)$, feasibility reduces to
$D_{ii}\ge |h_i|$ for all $i\in[n]$. Minimizing
$\sum_{i=1}^n D_{ii}^2$ therefore gives
$R(H)=\operatorname{Diag}(|h|)$, so $R$ is diagonally exact.
\end{proof}

\subsubsection{Proof of Proposition~\ref{prop:diagonal-curvature-separation}}
\begin{proof}
By Lemma~\ref{lem:compact-stationary-projections} and continuity of
$R$ and the piecewise Hessians, $d_\Omega$ is finite. Because each
$\Omega_j$ is compact and $m$ is finite, the same holds for
$e_\Omega(a)$ for every $a\in\R_+^n$. In addition, it follows from~\eqref{eq:w-diag-excess} that $e_\Omega$ is nonnegative and
coordinatewise monotone.
Every stationary point $z\in\Omega_j$ belongs to $\mathcal P_j(\Omega)$,
so \eqref{eq:w-diag-stationary} gives
$\rho_i(\nabla^2 f_j(z))\le [d_\Omega]_i$ for all $i\in[n]$.
Hence $\mathcal E_\Omega(0)=0$.

Suppose that $\mathcal E_\Omega(a)$ does not tend to zero as $a\to0$.
By \eqref{eq:w-diag-excess} and finiteness of $m$ and $n$, there exist
$\epsilon>0$, fixed indices $i\in[n]$ and $j\in[m]$, and a sequence
$\{x_\ell\}\subseteq\Omega_j$ such that
\[
    \nabla f(x_\ell)\to0,
    \qquad
    \rho_i(\nabla^2 f_j(x_\ell))>[d_\Omega]_i+\epsilon
    \quad\forall\ell.
\]
By compactness, we may assume that $x_\ell\to z\in\Omega_j$.
Continuity of $\nabla f$ gives $\nabla f(z)=0$, so
$z\in\mathcal P_j(\Omega)$. Passing to the limit and using
\eqref{eq:w-diag-stationary}, we obtain
\[
    [d_\Omega]_i+\epsilon
    \le \rho_i(\nabla^2 f_j(z))
    \le [d_\Omega]_i,
\]
a contradiction. Thus $\mathcal E_\Omega(a)\to0$ as $a\to0$.

Finally, fix $j\in[m]$ and $x\in\Omega_j$, and let $a:=|\nabla f(x)|$.
By \eqref{eq:w-diag-excess}, one has
\[
    \rho_i(\nabla^2 f_j(x))
    \le [d_\Omega]_i+[e_\Omega(a)]_i
    \qquad (i\in[n]).
\]
Hence $R(\nabla^2 f_j(x))\preceq B_\Omega(a)$. Since $R$ is a
diagonal envelope, this gives \eqref{eq:diagonal-curvature-bound}.
\end{proof}

\subsubsection{Proof of Theorem~\ref{thm:qualitative-diagonal-grad-gs}}
\begin{proof}
Let $x(t)$ and $g(t)$ be defined in \eqref{eq:segment-def}, and let
$j(t)$ be the index given by Lemma~\ref{lem:segment}. By convexity of
$\Omega$, $x(t)\in\Omega$ for all $t\in[0,1]$. Since
$x(t)\in\mathcal C_{j(t)}$, we have $x(t)\in\Omega_{j(t)}$.
By the definition of $a$, $|g(t)|\le a$ throughout $[0,1]$.
It then follows from \eqref{eq:diagonal-curvature-bound} and the
monotonicity of $\mathcal E_\Omega$ that
\[
    -B_\Omega(a)\preceq \nabla^2 f_{j(t)}(x(t))\preceq B_\Omega(a)
    \qquad \forall 0\le t\le1.
\]
Applying \eqref{eq:segment-integral} over $[0,1]$ and using
Lemma~\ref{lem:bilinear}, we obtain, for every $w\in\R^n$,
\begin{align*}
    |\langle\nabla f(v)-\nabla f(u),w\rangle|
    &= |\langle g(1)-g(0),w\rangle|\\
    &\le \int_0^1
        |w^\top\nabla^2 f_{j(t)}(x(t))(v-u)|\,\mathrm{d}t\\
    &\le \|v-u\|_{B_\Omega(a)}\|w\|_{B_\Omega(a)},
\end{align*}
which proves \eqref{eq:diagonal-grad-gs-bilinear}.
\end{proof}

\subsubsection{Coefficients for the diagonal curvature bound}

Fix a nonempty compact set $\Omega\subseteq\R^n$. For each $j\in[m]$
with $\Omega_j\neq\varnothing$, let
$\Lambda_j:=\Omega_j\cup\mathcal P_j(\Omega)$ and define
\begin{equation}\label{def:row-envelope-power-correction}
    q_j(a):=
    \begin{cases}
        \mathbf L_j(\Lambda_j)\mathbf T_j(\Omega)a,
            & \mathcal S_j\neq\varnothing,\\[3pt]
        c_j\|a\|_\infty,
            & \mathcal S_j=\varnothing,
    \end{cases}
    \quad \forall a\in\R_+^n.
\end{equation}
When $\mathcal S_j=\varnothing$, the entries of $c_j$ are given by
\[
    [c_j]_i
    := \max_{x\in\Omega_j}
       \frac{(\rho_i(\nabla^2 f_j(x))-[d_\Omega]_i)_+}
            {\|\nabla f(x)\|_\infty}
    \qquad \forall i\in[n].
\]
For $a\in\R_+^n$, define
\[
    q_\Omega(a):=
    \max_{\substack{j\in[m]\\\Omega_j\neq\varnothing}} q_j(a),
    \qquad
    \widetilde{\mathcal E}_\Omega(a):=
    \operatorname{Diag}(q_\Omega(a)).
\]

Consider each $j\in[m]$ with $\Omega_j\neq\varnothing$.
If $\mathcal S_j\neq\varnothing$, denote
$\mathbf Q_j:=\mathbf L_j(\Lambda_j)\mathbf T_j(\Omega)$ and define
$\tau_j\in\R_+^n$ by
\[
    [\tau_j]_i
    :=[\mathbf Q_j]_{ii}-\min_{s\in[n]}[\mathbf Q_j]_{si}
    \qquad \forall i\in[n].
\]
If $\mathcal S_j=\varnothing$, set $\tau_j:=0$. Define
\begin{equation}\label{def:row-envelope-simplified-coefficients}
    c_\Omega:=\max_{j,i}[\tau_j]_i,
    \qquad
    \beta_\Omega:=\max_{j,i}([q_j(\mathbf 1)]_i-[\tau_j]_i),
\end{equation}
where both maxima range over $i\in[n]$ and $j\in[m]$ with
$\Omega_j\neq\varnothing$. By \eqref{def:row-envelope-power-correction},
$q_j(\mathbf 1)=\mathbf Q_j\mathbf 1$ if $\mathcal S_j\neq\varnothing$
and $q_j(\mathbf 1)=c_j$ otherwise.

For the isotropic envelope, the entries of $\rho(\nabla^2 f_j(x))$
are identical. Thus, whenever $\mathcal S_j\neq\varnothing$, we may
choose $\mathbf L_j(\Lambda_j)$ in
Assumption~\ref{asp:row-envelope-regularity}(a) to have identical rows
by repeating any one of its rows. Then $\mathbf Q_j$ also has identical
rows, so for every $i\in[n]$, it holds that $[\tau_j]_i=[\mathbf Q_j]_{ii}-\min_{\ell\in[n]}[\mathbf Q_j]_{\ell i}=0$. Since $\tau_j=0$ by definition when $\mathcal S_j=\varnothing$,
this choice gives $c_\Omega=0$.

\subsubsection{Proof of Proposition~\ref{prop:row-envelope-excess-curvature}}
\begin{proof}
Fix $j\in[m]$ with $\Omega_j\neq\varnothing$. Suppose first that
$\mathcal S_j\neq\varnothing$. By
Lemma~\ref{lem:compact-stationary-projections},
$\Lambda_j=\Omega_j\cup\mathcal P_j(\Omega)$ is compact.
For any $x\in\Omega_j$, choose a nearest stationary point
$z=\pi_j(x)$ satisfying \eqref{eq:diag-component-error}. Since
$z\in\mathcal P_j(\Omega)$, we have
$\rho(\nabla^2 f_j(z))\le d_\Omega$. Hence, by
\eqref{eq:row-envelope-holder}, \eqref{eq:diag-component-error},
and the entrywise nonnegativity of $\mathbf L_j(\Lambda_j)$,
\begin{align*}
(\rho(\nabla^2 f_j(x))-d_\Omega)_+&\le
    |\rho(\nabla^2 f_j(x))-\rho(\nabla^2 f_j(z))|\\
    &\le \mathbf L_j(\Lambda_j)|x-z|\\
    &\le \mathbf L_j(\Lambda_j)\mathbf T_j(\Omega)|\nabla f(x)|\\
   &= q_j(|\nabla f(x)|).
\end{align*}

Suppose now that $\mathcal S_j=\varnothing$. Since $\nabla f$ is
continuous and nonzero on the compact set $\Omega_j$, we have
\[
\min_{y\in\Omega_j}\|\nabla f(y)\|_\infty>0.
\]
Moreover,
$\rho(\nabla^2 f_j(\cdot))$ is bounded on $\Omega_j$. Thus each
entry $[c_j]_i$ is finite, and the definition of $c_j$ gives, for
every $x\in\Omega_j$,
\[
(\rho(\nabla^2 f_j(x))-d_\Omega)_+
    \le c_j\|\nabla f(x)\|_\infty
    = q_j(|\nabla f(x)|).
\]

By \eqref{def:row-envelope-power-correction}, each $q_j$ is finite,
continuous, coordinatewise nondecreasing, and positively homogeneous.
The finite coordinatewise maximum $q_\Omega$ has the same properties,
as does $\widetilde{\mathcal E}_\Omega=\operatorname{Diag}(q_\Omega)$.

Finally, fix $a\in\R_+^n$. For every $j\in[m]$ and $x\in\Omega_j$
with $|\nabla f(x)|\le a$, the two cases above give
\[
(\rho(\nabla^2 f_j(x))-d_\Omega)_+
    \le q_j(|\nabla f(x)|)\le q_j(a)\le q_\Omega(a).
\]
Taking the supremum in each coordinate yields $e_\Omega(a)\le q_\Omega(a)$.
Applying $\operatorname{Diag}$ to both sides gives
\eqref{eq:row-envelope-excess-bound}.
\end{proof}

\subsubsection{Proof of Proposition~\ref{prop:row-envelope-simplified-bound}}
\begin{proof}
Fix any $a\in\R_+^n$, $j\in[m]$ with $\Omega_j\neq\varnothing$, and
$i\in[n]$. Suppose first that $\mathcal S_j\neq\varnothing$. Then
$q_j(a)=\mathbf Q_j a$. Since $\mathbf Q_j$ is entrywise nonnegative,
the definition of $\tau_j$ gives $0\le[\tau_j]_i\le[\mathbf Q_j]_{ii}$.
Hence
\begin{align*}
    [q_j(a)]_i
    &= [\tau_j]_i a_i
       +([\mathbf Q_j]_{ii}-[\tau_j]_i)a_i
       +\sum_{\ell\ne i}[\mathbf Q_j]_{i\ell}a_\ell\\
    &\le [\tau_j]_i a_i
       +\left(\sum_{\ell=1}^n[\mathbf Q_j]_{i\ell}-[\tau_j]_i\right)
        \|a\|_\infty\\
    &= [\tau_j]_i a_i
       +([q_j(\mathbf 1)]_i-[\tau_j]_i)\|a\|_\infty.
\end{align*}
If $\mathcal S_j=\varnothing$, the same bound holds with equality
since $\tau_j=0$ and $q_j(a)=c_j\|a\|_\infty$.

In both cases, $0\le[\tau_j]_i\le[q_j(\mathbf 1)]_i<\infty$.
Thus \eqref{def:row-envelope-simplified-coefficients} gives
$c_\Omega,\beta_\Omega\in[0,\infty)$ and
\[
    [q_j(a)]_i\le c_\Omega a_i+\beta_\Omega\|a\|_\infty.
\]
Taking the coordinatewise maximum over all $j$ with
$\Omega_j\neq\varnothing$ and applying $\operatorname{Diag}$ yields
\[
    \widetilde{\mathcal E}_\Omega(a)
    \preceq c_\Omega\operatorname{Diag}(a)+\beta_\Omega\|a\|_\infty I
    =\widehat{\mathcal E}_\Omega(a),
\]
which proves \eqref{eq:row-envelope-simplified-bound}.
\end{proof}

\subsubsection{Proof of Theorem~\ref{thm:diagonal-descent}}
\begin{proof}
If $\nabla f(x_0)=0$, the claims are immediate. Suppose that
$x_k\in\operatorname{int}\Omega$, $f(x_k)\le f(x_0)$, and
$g_k:=\nabla f(x_k)\neq0$. Recall that
$a_k=(I+\widehat C_\Omega)|g_k|$ and $P_k=\widehat B_\Omega(a_k)$.

\smallskip
\noindent\emph{Step 1. Curvature and gradient bounds along the trial segment.}
Fix $\delta>0$ and set
\[
    P_\delta:=\widehat B_\Omega(a_k+\delta\mathbf 1)+\delta I,
    \qquad s_\delta:=P_\delta^{-1}g_k.
\]
Let $y_\delta(t):=x_k-ts_\delta$ for $t\in[0,1]$. Let $\tau$ be
the first $t\in[0,1]$ at which $y_\delta(t)$ reaches $\partial\Omega$
or $|\partial_i f(y_\delta(t))|$ reaches $[a_k]_i+\delta$ for some
$i\in[n]$. Let $\tau:=1$ if neither event occurs. Since
$x_k\in\operatorname{int}\Omega$ and $|g_k|\le a_k$, continuity gives
$\tau>0$. For every $t\in[0,\tau]$, we have $y_\delta(t)\in\Omega$
and $|\nabla f(y_\delta(t))|\le a_k+\delta\mathbf 1$.

By Propositions~\ref{prop:diagonal-curvature-separation},
\ref{prop:row-envelope-excess-curvature}, and
\ref{prop:row-envelope-simplified-bound}, and the monotonicity of
$\widehat B_\Omega$, for every $j$ with $y_\delta(t)\in\Omega_j$,
\begin{align}
    \nabla^2 f_j(y_\delta(t))
    &\preceq B_\Omega(|\nabla f(y_\delta(t))|) \notag\\
    &\preceq \widehat B_\Omega(|\nabla f(y_\delta(t))|)
     \preceq P_\delta.
    \label{eq:diag-descent-hess}
\end{align}
The coupling bound~\eqref{eq:diag-unit-coupling} therefore gives,
for every $i\in[n]$,
\begin{align*}
    |[\nabla^2 f_j(y_\delta(t))s_\delta]_i|
    \le \sum_{\ell=1}^n [\widehat C_\Omega]_{i\ell}
        [P_\delta]_{\ell\ell}|[s_\delta]_\ell|= [\widehat C_\Omega|g_k|]_i,
\end{align*}
where the equality follows from $P_\delta s_\delta=g_k$ and the
positivity of the diagonal entries of $P_\delta$. Integrating along
the segment by Lemma~\ref{lem:segment}, we obtain
\begin{equation}\label{eq:diag-descent-grad}
    |\nabla f(y_\delta(t))|
    \le |g_k|+t\widehat C_\Omega|g_k|
    \le a_k
    \qquad \forall 0\le t\le\tau.
\end{equation}

\smallskip
\noindent\emph{Step 2. Descent along the regularized segment.}
Let $j(r)$ be the index given by Lemma~\ref{lem:segment} along
$y_\delta$. Integrating the objective derivative and applying
\eqref{eq:segment-integral}, we obtain, for $0\le t\le\tau$,
\begin{align}
    &f(y_\delta(t))-f(x_k) \notag\\
    &= -t\langle g_k,s_\delta\rangle
        +\int_0^t(t-r)s_\delta^\top
            \nabla^2 f_{j(r)}(y_\delta(r))s_\delta\,\mathrm{d}r
        \notag\\
    &\le -t\langle g_k,s_\delta\rangle
        +\frac{t^2}{2}s_\delta^\top P_\delta s_\delta
        \notag\\
    &= -t(1-t/2)\langle g_k,s_\delta\rangle,
    \label{eq:diag-descent-f}
\end{align}
where the inequality follows from \eqref{eq:diag-descent-hess}.

By \eqref{eq:diag-descent-grad}, every gradient coordinate is strictly
less than its threshold in absolute value at $t=\tau$. Moreover,
$\langle g_k,s_\delta\rangle=g_k^\top P_\delta^{-1}g_k>0$, so
\eqref{eq:diag-descent-f} gives $f(y_\delta(\tau))<f(x_k)\le f(x_0)$.
By \eqref{eq:diag-unit-boundary}, $y_\delta(\tau)\notin\partial\Omega$.
Thus neither event defining $\tau$ occurs. It follows that
$y_\delta([0,1])\subseteq\operatorname{int}\Omega$ and that
\eqref{eq:diag-descent-grad} and \eqref{eq:diag-descent-f} hold
throughout $[0,1]$.

\smallskip
\noindent\emph{Step 3. Passage to the pseudoinverse update.}
Since $x_k-s_\delta\in\Omega$ and $\Omega$ is compact, $s_\delta$
is bounded as $\delta\downarrow0$. Moreover, $P_\delta\to P_k$.
If $[P_k]_{ii}=0$, then
\[
    [g_k]_i=[P_\delta]_{ii}[s_\delta]_i\to0.
\]
Therefore, $[g_k]_i=0$, and hence $[s_\delta]_i=0$ for every $\delta>0$.
If $[P_k]_{ii}>0$, then
$[s_\delta]_i=[g_k]_i/[P_\delta]_{ii}\to[g_k]_i/[P_k]_{ii}$.
Consequently,
\[
    s_\delta\to P_k^\dagger g_k,
    \qquad
    \langle g_k,P_k^\dagger g_k\rangle
    =\|g_k\|_{P_k^\dagger}^2>0,
\]
where strict positivity follows from $g_k\ne0$ and $[g_k]_i=0$
whenever $[P_k]_{ii}=0$.

For every $t\in[0,1]$, closedness of $\Omega$ gives
$x_k-tP_k^\dagger g_k\in\Omega$. Letting $\delta\downarrow0$
in \eqref{eq:diag-descent-f} yields
\[
    f(x_k-tP_k^\dagger g_k)
    \le f(x_k)-t(1-t/2)\|g_k\|_{P_k^\dagger}^2.
\]
For $t\in(0,1]$, the right-hand side is strictly below $f(x_0)$.
By \eqref{eq:diag-unit-boundary}, the entire segment therefore lies
in $\operatorname{int}\Omega$. Since $x_{k+1}=x_k-P_k^\dagger g_k$
by \eqref{eq:diag-unit-method}, taking $t=1$ gives
\[
    f(x_k)-f(x_{k+1})\ge\tfrac12\|g_k\|_{P_k^\dagger}^2.
\]
This completes the induction.

\smallskip
\noindent\emph{Step 4. Iteration bound.}
For every $k<T_\epsilon$, we have
\[
\|g_k\|_{P_k^\dagger}>\epsilon.
\]
Thus each such update decreases
$f$ by at least $\epsilon^2/2$. Since the total decrease is at most
$\Delta_\Omega=f(x_0)-\min_{x\in\Omega}f(x)$, summing gives
\[
    T_\epsilon
    \le \left\lceil\frac{2\Delta_\Omega}{\epsilon^2}\right\rceil,
\]
as claimed in \eqref{eq:diag-unit-rate}.
\end{proof}

\subsection{Proofs of the Main Results in Section~\ref{sec:mdop-separation}}

\subsubsection{Diagonal operator envelopes}

\begin{example}\label{ex:operator-envelope}
\begin{enumerate}
\item[(i)] \emph{Isotropic envelope.} $\mathsf R(\mathsf H):=\|\mathsf H\|_{F\to F}\mathsf I$.
\item[(ii)] \emph{Block row-sum envelope.} $\rho_i(\mathsf H):=
    \sum_{\ell=1}^s\|\Pi_i\mathsf H\Pi_\ell\|_{F\to F}$ for any $i\in[s]$.
\item[(iii)] \emph{Minimum-norm envelope.}\\
$\mathsf R(\mathsf H):=
    \operatorname*{arg\,min}_{\mathsf A\in\mathbb D_+(\Pi)}
    \{\|\mathsf A\|_{\mathrm{HS}}^2:
       -\mathsf A\preceq\mathsf H\preceq\mathsf A\}$, where $\|\cdot\|_{\mathrm{HS}}$ denotes the Hilbert--Schmidt norm.
In particular,
$\|\mathsf D(b)\|_{\mathrm{HS}}^2
=\sum_{i=1}^s(\dim\mathbb V_i)b_i^2$.
\end{enumerate}
\end{example}

Both (ii) and (iii) are \emph{diagonally exact}, which means that $\mathsf R(\mathsf D(h))=\mathsf D(|h|)$ for every $h\in\mathbb R^s$. The isotropic envelope assigns the same weight $\|h\|_\infty$ to every subspace and therefore fails to be diagonally exact in general.
\begin{proof}
(i) Since $\mathsf H$ is self-adjoint,
\[
    -\|\mathsf H\|_{F\to F}\mathsf I
    \preceq \mathsf H
    \preceq \|\mathsf H\|_{F\to F}\mathsf I.
\]
By definition, $\mathsf R$ is continuous and $\mathsf R(0)=0$.

(ii) Define $h_{i\ell}:=\|\Pi_i\mathsf H\Pi_\ell\|_{F\to F}$.
Self-adjointness gives $h_{i\ell}=h_{\ell i}$. For any $Z\in\mathbb V$,
let $z_i:=\|\Pi_i Z\|_F$. By orthogonality and the Cauchy--Schwarz inequality, one has
\begin{align*}
    |\langle Z,\mathsf H[Z]\rangle|
    &\le \sum_{i,\ell=1}^s h_{i\ell}z_i z_\ell\le \tfrac12\sum_{i,\ell=1}^s h_{i\ell}(z_i^2+z_\ell^2)\\
    &= \sum_{i=1}^s \rho_i(\mathsf H)z_i^2
     = \langle Z,\mathsf R(\mathsf H)[Z]\rangle.
\end{align*}
Hence, $-\mathsf R(\mathsf H)\preceq\mathsf H\preceq\mathsf R(\mathsf H)$. Because
each $\rho_i$ is a sum of block norms, $\mathsf R$ is continuous
and $\mathsf R(0)=0$. For $\mathsf H=\mathsf D(h)$, the off-diagonal
blocks vanish and the $i$th diagonal block is $h_i\Pi_i$. Thus
$\rho_i(\mathsf D(h))=|h_i|$ on each nonzero subspace, giving
$\mathsf R(\mathsf D(h))=\mathsf D(|h|)$.

(iii) The feasible set is closed, convex, and contains the operator
$\|\mathsf H\|_{F\to F}\mathsf I$. Since $\|\mathsf A\|_{\mathrm{HS}}^2$
is coercive and strictly convex, the minimizer $\mathsf R(\mathsf H)$
exists and is unique. In particular, $\mathsf R(0)=0$.

To prove continuity, let $\mathsf H_\ell\to\mathsf H$ and set
$\delta_\ell:=\|\mathsf H_\ell-\mathsf H\|_{F\to F}$. Since
$\mathsf R(\mathsf H)+\delta_\ell\mathsf I$ is feasible for
$\mathsf H_\ell$, optimality gives
\begin{equation}\label{eq:mdop-envelope-continuity}
    \|\mathsf R(\mathsf H_\ell)\|_{\mathrm{HS}}^2
    \le \|\mathsf R(\mathsf H)+\delta_\ell\mathsf I\|_{\mathrm{HS}}^2.
\end{equation}
Thus $\{\mathsf R(\mathsf H_\ell)\}$ is bounded. By closedness of the
constraints, any accumulation point $\overline{\mathsf A}$ is feasible
for $\mathsf H$. Passing to the limit along the corresponding
subsequence in \eqref{eq:mdop-envelope-continuity} gives
$\|\overline{\mathsf A}\|_{\mathrm{HS}}^2
\le\|\mathsf R(\mathsf H)\|_{\mathrm{HS}}^2$. By uniqueness,
$\overline{\mathsf A}=\mathsf R(\mathsf H)$. Hence
$\mathsf R(\mathsf H_\ell)\to\mathsf R(\mathsf H)$.

For $\mathsf H=\mathsf D(h)$, feasibility of $\mathsf D(b)$ reduces
to $b_i\ge |h_i|$ on each nonzero subspace. Minimizing
\[
    \|\mathsf D(b)\|_{\mathrm{HS}}^2
    =\sum_{i=1}^s(\dim\mathbb V_i)b_i^2
\]
therefore gives $\mathsf R(\mathsf D(h))=\mathsf D(|h|)$, so
$\mathsf R$ is diagonally exact.
\end{proof}

\subsubsection{Proof of Proposition~\ref{prop:mdop-separation}}
\begin{proof}
By Lemma~\ref{lem:compact-stationary-projections} and continuity of
$\mathsf R$ and the piecewise Hessians, $d_\Omega$ is finite.
Since each $\Omega_j$ is compact and $m$ is finite, the same holds
for $e_\Omega(a)$ for every $a\in\R_+^s$. Nonnegativity and
coordinatewise monotonicity follow from \eqref{eq:mdop-excess}.
Every stationary point $Z\in\Omega_j$ belongs to $\mathcal P_j(\Omega)$,
so \eqref{eq:mdop-stationary} gives
$\rho_i(\nabla^2 f_j(Z))\le[d_\Omega]_i$ for all $i\in[s]$.
Hence $\mathsf E_\Omega(0)=0$.

Suppose that $\|\mathsf E_\Omega(a)\|_{F\to F}$ does not tend to zero
as $a\to0$. Since $\|\mathsf E_\Omega(a)\|_{F\to F}\le\|e_\Omega(a)\|_\infty$
and there are finitely many indices, \eqref{eq:mdop-excess} gives
$\epsilon>0$, fixed indices $i\in[s]$ and $j\in[m]$, and a sequence
$\{X_\ell\}\subseteq\Omega_j$ such that
\[
    |\nabla f(X_\ell)|_\Pi\to0,
    \qquad
    \rho_i(\nabla^2 f_j(X_\ell))>[d_\Omega]_i+\epsilon
    \quad\forall\ell.
\]
By compactness, we may assume that $X_\ell\to Z\in\Omega_j$.
Orthogonality gives
$\|\nabla f(X_\ell)\|_F=\||\nabla f(X_\ell)|_\Pi\|\to0$.
Thus $\nabla f(Z)=0$ and $Z\in\mathcal P_j(\Omega)$. Passing to the
limit in the curvature inequality and using \eqref{eq:mdop-stationary}
yields
\[
    [d_\Omega]_i+\epsilon
    \le \rho_i(\nabla^2 f_j(Z))
    \le [d_\Omega]_i,
\]
a contradiction. Hence $\|\mathsf E_\Omega(a)\|_{F\to F}\to0$ as $a\to0$.

Finally, fix $j\in[m]$ and $X\in\Omega_j$, and let
$a:=|\nabla f(X)|_\Pi$. By \eqref{eq:mdop-excess},
\[
    \rho_i(\nabla^2 f_j(X))
    \le [d_\Omega]_i+[e_\Omega(a)]_i
    \qquad (i\in[s]).
\]
Applying $\mathsf D$ gives
$\mathsf R(\nabla^2 f_j(X))\preceq\mathsf B_\Omega(a)$.
Since $\mathsf R$ is a diagonal operator envelope, this proves
\eqref{eq:mdop-curvature-bound}.
\end{proof}

\subsubsection{Proof of Theorem~\ref{thm:mdop-segment}}
\begin{proof}
Let $Z(t):=X+t(Y-X)$ and $G(t):=\nabla f(Z(t))$ for $t\in[0,1]$.
Let $j(t)$ be the index given as in Lemma~\ref{lem:segment} under
vectorization. By convexity of $\Omega$, one has $Z(t)\in\Omega_{j(t)}$
for all $t\in[0,1]$. Since $|G(t)|_\Pi\le a$ by the definition of $a$,
the curvature bound \eqref{eq:mdop-curvature-bound} and monotonicity
of $\mathsf E_\Omega$ give
\[
    -\mathsf B_\Omega(a)
    \preceq \nabla^2 f_{j(t)}(Z(t))
    \preceq \mathsf B_\Omega(a)
    \qquad \forall 0\le t\le1.
\]
Applying \eqref{eq:segment-integral} over $[0,1]$ and using
Lemma~\ref{lem:bilinear} under vectorization, we obtain, for every
$W\in\mathbb V$,
\begin{align*}
    |\langle\nabla f(Y)-\nabla f&(X),W\rangle|
    = |\langle G(1)-G(0),W\rangle|\\
    &\le \int_0^1
    |\langle W,\nabla^2 f_{j(t)}(Z(t))[Y-X]\rangle|\,\mathrm{d}t\\
    &\le \|Y-X\|_{\mathsf B_\Omega(a)}\|W\|_{\mathsf B_\Omega(a)},
\end{align*}
which proves \eqref{eq:mdop-grad-gs-bilinear}.
\end{proof}

\subsubsection{Coefficients for the diagonal operator curvature bound}

Fix a nonempty compact set $\Omega\subseteq\mathbb V$. For each
$j\in[m]$ with $\Omega_j\ne\varnothing$, let
$\Lambda_j:=\Omega_j\cup\mathcal P_j(\Omega)$ and define
\begin{equation}\label{def:mdop-correction}
    q_j(a):=
    \begin{cases}
        \mathbf L_j(\Lambda_j)\mathbf T_j(\Omega)a,
            & \mathcal S_j\ne\varnothing,\\[3pt]
        c_j\|a\|_\infty,
            & \mathcal S_j=\varnothing
    \end{cases}
    \quad \forall a\in\R_+^s.
\end{equation}
When $\mathcal S_j=\varnothing$, the entries of $c_j$ are given by
\[
    [c_j]_i
    := \max_{X\in\Omega_j}
       \frac{(\rho_i(\nabla^2 f_j(X))-[d_\Omega]_i)_+}
            {\||\nabla f(X)|_\Pi\|_\infty}
    \qquad \forall i\in[s].
\]
Each entry is finite since the numerator is continuous and the
denominator is continuous and strictly positive on the compact set
$\Omega_j$. For $a\in\R_+^s$, define
\[
    q_\Omega(a)
    :=\max_{\substack{j\in[m]\\\Omega_j\ne\varnothing}}q_j(a),
    \qquad
    \widetilde{\mathsf E}_\Omega(a):=\mathsf D(q_\Omega(a)).
\]

For each $j\in[m]$ with $\Omega_j\ne\varnothing$ and
$\mathcal S_j\ne\varnothing$, let
$\mathbf Q_j:=\mathbf L_j(\Lambda_j)\mathbf T_j(\Omega)$ and define
$\tau_j\in\R_+^s$ by
\[
    [\tau_j]_i
    :=[\mathbf Q_j]_{ii}-\min_{\ell\in[s]}[\mathbf Q_j]_{\ell i}
    \qquad\forall i\in[s].
\]
If $\Omega_j\ne\varnothing$ and $\mathcal S_j=\varnothing$, set
$\tau_j:=0$. Define
\begin{equation}\label{def:mdop-structured-coefficients}
    c_\Omega:=\max_{j,i}[\tau_j]_i,
    \qquad
    \beta_\Omega:=\max_{j,i}([q_j(\mathbf 1)]_i-[\tau_j]_i),
\end{equation}
where both maxima range over $i\in[s]$ and $j\in[m]$ with
$\Omega_j\ne\varnothing$.

\subsubsection{Proof of Proposition~\ref{prop:mdop-excess-bound}}
\begin{proof}
Fix $j\in[m]$ with $\Omega_j\neq\varnothing$. Suppose first that
$\mathcal S_j\neq\varnothing$. By
Lemma~\ref{lem:compact-stationary-projections},
$\Lambda_j=\Omega_j\cup\mathcal P_j(\Omega)$ is compact.
For any $X\in\Omega_j$, choose a nearest stationary point
$Z=\pi_j(X)$ satisfying \eqref{eq:mdop-gradient-error}. Since
$Z\in\mathcal P_j(\Omega)$, we have $\rho(\nabla^2 f_j(Z))\le d_\Omega$.
Hence, by \eqref{eq:mdop-envelope-lipschitz},
\eqref{eq:mdop-gradient-error}, and the entrywise nonnegativity of
$\mathbf L_j(\Lambda_j)$,
\begin{align*}
    &(\rho(\nabla^2 f_j(X))-d_\Omega)_+\\
    &\le|\rho(\nabla^2 f_j(X))-\rho(\nabla^2 f_j(Z))|\\
    &\le \mathbf L_j(\Lambda_j)|X-Z|_\Pi\\
    &\le \mathbf L_j(\Lambda_j)\mathbf T_j(\Omega)|\nabla f(X)|_\Pi
     = q_j(|\nabla f(X)|_\Pi).
\end{align*}

Suppose now that $\mathcal S_j=\varnothing$. The function
$X\mapsto\||\nabla f(X)|_\Pi\|_\infty$ is continuous
and positive on the compact set $\Omega_j$, so its minimum is positive.
Moreover, $\rho(\nabla^2 f_j(\cdot))$ is bounded on $\Omega_j$.
Thus each entry $[c_j]_i$ is finite, and the definition of $c_j$
gives, for every $X\in\Omega_j$,
\begin{align*}
(\rho(\nabla^2 f_j(X))-d_\Omega)_+&\le c_j\||\nabla f(X)|_\Pi\|_\infty\\
&= q_j(|\nabla f(X)|_\Pi).
\end{align*}

By \eqref{def:mdop-correction}, each $q_j$ is finite, continuous,
coordinatewise nondecreasing, and positively homogeneous. Its finite
coordinatewise maximum $q_\Omega$ has the same properties. These yield
the stated properties of $\widetilde{\mathsf E}_\Omega$ since
$\widetilde{\mathsf E}_\Omega(a)=\mathsf D(q_\Omega(a))$.

Finally, fix $a\in\R_+^s$. For every $j\in[m]$ and $X\in\Omega_j$
with $|\nabla f(X)|_\Pi\le a$, the two cases above give
\[
(\rho(\nabla^2 f_j(X))-d_\Omega)_+
    \le q_j(|\nabla f(X)|_\Pi)\le q_j(a)\le q_\Omega(a).
\]
Taking the supremum in each coordinate yields $e_\Omega(a)\le q_\Omega(a)$.
Applying $\mathsf D$ to both sides gives \eqref{eq:mdop-excess-bound}.
\end{proof}

\subsubsection{Proof of Proposition~\ref{prop:mdop-structured-bound}}
\begin{proof}
Fix any $a\in\R_+^s$, $j\in[m]$ with $\Omega_j\neq\varnothing$, and
$i\in[s]$. Suppose first that $\mathcal S_j\neq\varnothing$. Then
$q_j(a)=\mathbf Q_j a$. Since $\mathbf Q_j$ is entrywise nonnegative,
the definition of $\tau_j$ gives $0\le[\tau_j]_i\le[\mathbf Q_j]_{ii}$.
Retaining the term $[\tau_j]_i a_i$ and using $a_\ell\le\|a\|_\infty$
in the remaining terms, we obtain
\begin{align*}
    [q_j(a)]_i
    &\le [\tau_j]_i a_i
       +\left(\sum_{\ell=1}^s[\mathbf Q_j]_{i\ell}-[\tau_j]_i\right)
        \|a\|_\infty\\
    &= [\tau_j]_i a_i
       +([q_j(\mathbf 1)]_i-[\tau_j]_i)\|a\|_\infty.
\end{align*}
If $\mathcal S_j=\varnothing$, the same bound holds with equality
since $\tau_j=0$ and $q_j(a)=c_j\|a\|_\infty$.

In both cases, $0\le[\tau_j]_i\le[q_j(\mathbf 1)]_i<\infty$.
Thus the coefficients $c_\Omega$ and $\beta_\Omega$ in
\eqref{def:mdop-structured-coefficients} are finite and nonnegative,
and
\[
    [q_j(a)]_i\le c_\Omega a_i+\beta_\Omega\|a\|_\infty.
\]
Taking the coordinatewise maximum over all $j$ with
$\Omega_j\neq\varnothing$ and applying $\mathsf D$ yields
\[
    \widetilde{\mathsf E}_\Omega(a)
    \preceq c_\Omega\mathsf D(a)+\beta_\Omega\|a\|_\infty\mathsf I
    =\widehat{\mathsf E}_\Omega(a),
\]
which proves \eqref{eq:mdop-structured-bound}.
\end{proof}

\subsubsection{Proof of Theorem~\ref{thm:mdop-descent}}
\begin{proof}
If $\nabla f(X_0)=0$, the claims are immediate. Suppose that
$X_k\in\operatorname{int}\Omega$, $f(X_k)\le f(X_0)$, and
$G_k:=\nabla f(X_k)\ne0$. Fix the decomposition chosen at iteration
$k$ throughout this update. Let $u_k:=|G_k|_{\Pi_k}$, so that
$a_k=(I_{s_k}+C_k)u_k$ and $\mathsf P_k=\widehat{\mathsf B}_k(a_k)$.

\smallskip
\noindent\emph{Step 1. Curvature and gradient bounds along the trial segment.}
Fix $\delta>0$ and set
\[
    \mathsf P_\delta
    :=\widehat{\mathsf B}_k(a_k+\delta\mathbf 1)+\delta\mathsf I,
    \qquad
    S_\delta:=\mathsf P_\delta^{-1}[G_k].
\]
Let $Y_\delta(t):=X_k-tS_\delta$ for $t\in[0,1]$. Let $\tau$ be the
first $t\in[0,1]$ at which $Y_\delta(t)$ reaches $\partial\Omega$ or
$\|\Pi_{k,i}\nabla f(Y_\delta(t))\|_F$ reaches $[a_k]_i+\delta$
for some $i\in[s_k]$. Set $\tau:=1$ if neither event occurs.
Since $X_k\in\operatorname{int}\Omega$ and $u_k\le a_k$, continuity
gives $\tau>0$. For every $t\in[0,\tau]$, we have $Y_\delta(t)\in\Omega$
and $|\nabla f(Y_\delta(t))|_{\Pi_k}\le a_k+\delta\mathbf 1$.

For the chosen decomposition, Propositions~\ref{prop:mdop-separation},
\ref{prop:mdop-excess-bound}, and~\ref{prop:mdop-structured-bound},
together with monotonicity of $\widehat{\mathsf B}_k$, give
\begin{align}
    \nabla^2 f_j(Y_\delta(t))
    &\preceq \mathsf B_\Omega(|\nabla f(Y_\delta(t))|_{\Pi_k}) \notag\\
    &\preceq \widehat{\mathsf B}_k(a_k+\delta\mathbf 1)
     \preceq \mathsf P_\delta
    \label{eq:mdop-descent-hess}
\end{align}
whenever $Y_\delta(t)\in\Omega_j$. Let $[p_\delta]_i
:=[b_k(a_k+\delta\mathbf 1)]_i+\delta$ denote the weight of
$\mathsf P_\delta$ on $\mathbb V_{k,i}$. Since
$\mathsf P_\delta[S_\delta]=G_k$, we have
$[p_\delta]_i\Pi_{k,i}S_\delta=\Pi_{k,i}G_k$.
Thus, the coupling bound~\eqref{eq:mdop-coupling} and monotonicity of
the weights give, for every $i\in[s_k]$,
\begin{align*}
    &\|\Pi_{k,i}\nabla^2 f_j(Y_\delta(t))[S_\delta]\|_F\\
    &\le \sum_{\ell=1}^{s_k}
        [C_k]_{i\ell}[p_\delta]_\ell\|\Pi_{k,\ell}S_\delta\|_F
     = [C_k u_k]_i.
\end{align*}
Applying Lemma~\ref{lem:segment} under vectorization and integrating
with the projectors held fixed, we obtain
\begin{equation}\label{eq:mdop-descent-grad}
    |\nabla f(Y_\delta(t))|_{\Pi_k}
    \le u_k+tC_k u_k\le a_k
    \qquad \forall 0\le t\le\tau.
\end{equation}

\smallskip
\noindent\emph{Step 2. Descent along the regularized segment.}
Let $h(t):=f(Y_\delta(t))$. By Lemma~\ref{lem:segment}, $h'$ is
absolutely continuous and, for almost every $t\in[0,\tau]$,
\begin{align*}
 h''(t) & =\langle S_\delta,\nabla^2 f_{j(t)}(Y_\delta(t))[S_\delta]\rangle\\
&\le \langle S_\delta,\mathsf P_\delta[S_\delta]\rangle =\langle G_k,S_\delta\rangle,
\end{align*}
where the inequality uses~\eqref{eq:mdop-descent-hess}.
Since $h'(0)=-\langle G_k,S_\delta\rangle$, integration gives for all $0\le t\le\tau$,
\begin{align}
    f(Y_\delta(t))-f(X_k)
    &=t h'(0)+\int_0^t(t-r)h''(r)\,\mathrm{d}r \notag\\
    &\le -t(1-t/2)\langle G_k,S_\delta\rangle.
    \label{eq:mdop-descent-f}
\end{align}

By \eqref{eq:mdop-descent-grad}, each projected gradient norm is
strictly below its threshold at $t=\tau$. Moreover, $\mathsf P_\delta$
is positive definite and $G_k\ne0$, so $\langle G_k,S_\delta\rangle>0$.
Hence \eqref{eq:mdop-descent-f} gives
$f(Y_\delta(\tau))<f(X_k)\le f(X_0)$. By \eqref{eq:mdop-boundary},
$Y_\delta(\tau)\notin\partial\Omega$. Thus neither event defining
$\tau$ occurs, and $Y_\delta([0,1])\subseteq\operatorname{int}\Omega$.
Both \eqref{eq:mdop-descent-grad} and \eqref{eq:mdop-descent-f}
therefore hold throughout $[0,1]$.

\smallskip
\noindent\emph{Step 3. Passage to the pseudoinverse update.}
Since $X_k-S_\delta\in\Omega$ and $\Omega$ is compact, $S_\delta$
is bounded as $\delta\downarrow0$. By continuity of the weights,
$[p_\delta]_i\to [b_k(a_k)]_i$ for each $i\in[s_k]$.
If $[b_k(a_k)]_i=0$, then
\[
    \Pi_{k,i}G_k=[p_\delta]_i\Pi_{k,i}S_\delta\to0.
\]
Thus $\Pi_{k,i}G_k=0$, and hence $\Pi_{k,i}S_\delta=0$ for every
$\delta>0$. If $[b_k(a_k)]_i>0$, then
\[
    \Pi_{k,i}S_\delta
    =\frac{\Pi_{k,i}G_k}{[p_\delta]_i}
    \to\frac{\Pi_{k,i}G_k}{[b_k(a_k)]_i}.
\]
It follows that $S_\delta\to S_k:=\mathsf P_k^\dagger[G_k]$.
Since $G_k\ne0$ and its projection vanishes on every zero-weight
subspace, $\langle G_k,S_k\rangle=\|G_k\|_{\mathsf P_k^\dagger}^2>0$.

For every $t\in[0,1]$, closedness of $\Omega$ gives
$X_k-tS_k\in\Omega$. Letting $\delta\downarrow0$ in
\eqref{eq:mdop-descent-f} yields
\[
    f(X_k-tS_k)
    \le f(X_k)-t(1-t/2)\|G_k\|_{\mathsf P_k^\dagger}^2.
\]
For $t\in(0,1]$, the right-hand side is strictly below $f(X_0)$.
By \eqref{eq:mdop-boundary}, the entire segment therefore lies in
$\operatorname{int}\Omega$. Since $X_{k+1}=X_k-S_k$ by
\eqref{eq:mdop-update}, taking $t=1$ gives
\[
    f(X_k)-f(X_{k+1})
    \ge \tfrac12\|G_k\|_{\mathsf P_k^\dagger}^2.
\]
This completes the induction.

\smallskip
\noindent\emph{Step 4. Iteration bound.}
For every $k<T_\epsilon$, we have
\[
\|G_k\|_{\mathsf P_k^\dagger}>\epsilon.
\]
Thus each such update decreases $f$ by at least $\epsilon^2/2$.
Since the total decrease is at most
$\Delta_\Omega=f(X_0)-\min_{X\in\Omega}f(X)$, summing gives
\[
    T_\epsilon
    \le \left\lceil\frac{2\Delta_\Omega}{\epsilon^2}\right\rceil,
\]
as claimed in \eqref{eq:mdop-rate}.
\end{proof}

\section{Experimental Details}\label{app:experiment}

\subsection{The Scalar Rule}\label{app:exp-scalar}
\paragraph{Objectives.}
\begin{itemize}
\item \emph{Matrix factorization:} $f(X)=\tfrac12\|XX^\top-A\|_F^2$ with
$X\in\R^{20\times3}$ and $A=Q\operatorname{diag}(4,2,1)Q^\top$, where $Q$
has orthonormal columns from the thin QR factorization of a standard
Gaussian $20\times3$ matrix. The reference minimizer is
$X_*=Q\operatorname{diag}(2,\sqrt2,1)$, and
$\lambda_{\max}(\nabla^2 f(X_*))=16$.
\item \emph{Regularized softmax regression:} the $537$ images of the
digits $0$, $1$, and $2$ in the handwritten-digits data
\citep{alpaydin1998optdigits}, loaded with scikit-learn
\texttt{load\_digits}. Pixels are divided by $16$, centered, and projected
onto the first $12$ principal components without whitening. The objective
is the mean cross-entropy of a linear model $W\in\R^{12\times3}$ plus
$\tfrac{\lambda}{2}\|W\|_F^2$ with $\lambda=0.02$. The reference minimizer
comes from Newton's method with backtracking, stopped at
$\|\nabla f\|_F<2\times10^{-15}$. The eigendecomposition of the
$36\times36$ Hessian gives $\lambda_{\max}(\nabla^2 f(X_*))=0.1360$.
\item \emph{Gaussian denoising:} a tied linear model $BB^\top(Y+\xi)$ with
$B\in\R^{32\times8}$ predicts the noise $\xi$ from the noisy input
$Y+\xi$, where $Y,\xi\sim\mathcal N(0,I_{32})$ are independent. With
$X=\sqrt2\,B$, twice the gap between the population half-squared error
and its minimum is $f(X)=\tfrac12\|X^\top X-I_8\|_F^2$. The reference
minimizer $X_*$ has orthonormal columns from the thin QR factorization of
a standard Gaussian $32\times8$ matrix, so $X_*^\top X_*=I_8$ and
$\lambda_{\max}(\nabla^2 f(X_*))=4$.
\end{itemize}
In all three examples, $\Gamma_\Omega=\lambda_{\max}(\nabla^2 f(X_*))$ for
the small perturbations used in Section~\ref{sec:exp-scalar}. The nearest
stationary points are minimizers: regularized softmax regression has a
unique minimizer, and in matrix factorization and Gaussian denoising the
minimizers are related by an orthogonal symmetry, so they share the
Hessian spectrum of $X_*$. These Hessians are positive semidefinite, so
their operator norm is $\lambda_{\max}(\nabla^2 f(X_*))$.

\paragraph{Protocol.}
All runs use the update
\[
    X_{k+1}=X_k-\frac{\eta\,\nabla f(X_k)}{\tau+\|\nabla f(X_k)\|_F}
\]
without momentum. Each run starts from
$X_0=X_*+0.02\eta v$,
where $v$ is the top Hessian eigenvector with
$\|v\|_F=1$. Let $G_0=\|\nabla f(X_0)\|_F$ and
\[G_{\rm tail}=\max_{900\le k\le999}\|\nabla f(X_k)\|_F.\] 
Panels~(a)--(c)
of Figure~\ref{fig:scalar-damping} plot $G_{\rm tail}/G_0$ for
\[\eta\!\!\in\!\!\{0.003,\!0.01,\!0.03\}, r\!\!\in\!\!\{0.5,\!0.7,\!0.85,\!0.95,\!1.05,\!1.2,\!1.5\!,2\},\]
with $\tau=r\eta\lambda_{\max}(\nabla^2 f(X_*))/2$, and draw
ratios below $10^{-14}$ at $10^{-14}$. Panel~(d) plots $G_{\rm tail}$ at
$\tau=0$ for $\eta\in\{0.001,0.003,0.01,0.03\}$ ($12$ runs) with the
slope-one reference line $0.045\,\eta$, and each slope is a
least-squares fit on log--log axes. One NumPy generator,
\texttt{default\_rng(27)}, produces the random matrices. 

Table~\ref{tab:scalar-damping-diagnostics} summarizes the runs. For
$r<1$, the iterates do not converge but oscillate along $v$ with a fixed
amplitude. Near $X_*$, the effective step $\eta/(\tau+\|\nabla f\|_F)$
exceeds the stability limit $2/\lambda_{\max}(\nabla^2 f(X_*))$, so the
oscillation grows until the step falls to this limit, which happens at
$\|\nabla f\|_F=(1-r)\eta\lambda_{\max}(\nabla^2 f(X_*))/2$. Since
$G_0\approx0.02\,\eta\,\lambda_{\max}(\nabla^2 f(X_*))$, this predicts
$G_{\rm tail}/G_0=25(1-r)$ for every problem and every $\eta$. All $36$
runs with $r<1$ match this prediction to within $0.2\%$.

\begin{table}[!htbp]
    \centering
    \caption{Scalar damping diagnostics. The middle columns give the
    smallest $G_{\rm tail}/G_0$ at $r=0.95$ and the largest at $r=1.05$
    over the three values of $\eta$. The slope is the log--log slope of
    $G_{\rm tail}$ against $\eta$ at $\tau=0$.}
    \label{tab:scalar-damping-diagnostics}
    \small
    \begin{tabular}{@{}lrrr@{}}
        \toprule
        Problem & $r=0.95$ & $r=1.05$ & Slope\\
        \midrule
        Matrix factorization & $1.24942$ & $6.64\times10^{-12}$ & $0.9955$\\
        Softmax regression & $1.24996$ & $1.13\times10^{-12}$ & $1.0031$\\
        Gaussian denoising & $1.24882$ & $2.66\times10^{-11}$ & $1.0074$\\
        \bottomrule
    \end{tabular}
\end{table}

\subsection{CIFAR-10 MLP}\label{app:exp-cifar}
\paragraph{Problem.}
We use the first $500$ training images of each CIFAR-10 class
($5{,}000$ images), scaled to $[0,1]$ and standardized per channel with
the mean and standard deviation of this subset. This is a full-batch
setting similar to \citet{cohen2021edge}. The network is a fully connected
$\tanh$ MLP with widths $3072$--$512$--$512$--$10$ and no biases
($1.84$M parameters), initialized with independent
$\mathcal N(0,1/\text{fan-in})$ entries. The objective is
\[
    f(W)=\frac1{2n}\sum_{i=1}^n\|\mathrm{net}_W(x_i)-e_{y_i}\|_2^2
    +\frac{\lambda}{2}\sum_{\ell=1}^3\|W_\ell\|_F^2,
\]
where $e_y$ is the one-hot label and $\lambda=10^{-3}$. All gradients are
full batch.

\paragraph{Reference point.}
From the initialization, we run GD with Nesterov momentum $0.95$ and step
size $10^{-3}$ for $3\times10^5$ updates. The endpoint $W_*$ has
$f(W_*)=0.0285$ and $\|\nabla f(W_*)\|_F=5.51\times10^{-4}$, against
$12.4$ at initialization. The gradient component along the top Hessian
eigenvector $v$ is $2.9\times10^{-11}$. Power iteration gives
$\lambda_{\max}(\nabla^2 f(W_*))=966.41$, the block maxima $d_\ell$, and
$\rho_{\rm blk}$. Lanczos with $1000$ iterations and full
reorthogonalization reproduces $966.41$ and $\rho_{\rm blk}=2.268$. Its
smallest Ritz value is $-3.58\times10^{-4}$, about $4\times10^{-7}$ times
$\lambda_{\max}$. At the step sizes used below, a direction with this
curvature grows by less than $2\%$ over $10^4$ updates.

\paragraph{Local runs.}
Each run starts from $W_0=W_*+\delta$ with
$\delta=\|\delta\|\,(\sqrt{1-0.1^2}\,v+0.1\,u)$, where $u$ is a random
unit direction. For damped runs,
$\|\delta\|=0.04\,\tau_{\min}/\lambda_{\max}(\nabla^2 f(W_*))$, where
$\tau_{\min}$ is the smallest damping in the run, so the initial gradient
is about $4\%$ of every damping. With a shared damping, this is
$\|\delta\|=0.02\,r\eta$. The undamped controls use
$\|\delta\|=0.01\,\eta$, and GD uses $\|\delta\|=1.7\times10^{-5}$. The runs
use no momentum and $10^4$ updates, with
$\tau=r\eta\lambda_{\max}(\nabla^2 f(W_*))/2$ on the grid
$r\in\{0.5,0.7,0.85,0.95,1.05,1.2,1.5,2\}$. Damped sign descent uses
$\eta\in\{3\times10^{-5},3\times10^{-4}\}$. Exact damped Muon uses
$\eta\in\{3\times10^{-3},3\times10^{-2}\}$ and computes the filter from an
eigendecomposition of the Gram matrix. The Newton--Schulz and layerwise
variants use $\eta=10^{-2}$. GD uses the step size
$\gamma\cdot2/\lambda_{\max}(\nabla^2 f(W_*))$ with $\gamma\in\{0.5,0.9,1.1\}$,
which corresponds to $r=1/\gamma$.

\paragraph{Amplification.}
Let $a_k=\langle W_k-W_*,v\rangle$, and let $b_k$ be the same quantity for
a run started at $W_*$ with $\delta=0$. Subtracting $b_k$ removes the drift
caused by the small residual gradient at $W_*$. With $e_k=a_k-b_k$, the
measured amplification is the geometric mean of $|e_{k+1}/e_k|$ over the
first $60$ updates, restricted to steps with
$10^{-3}|a_0|<|e_k|<3|a_0|$. Table~\ref{tab:cifar-local-factors} lists the
results. Damped sign descent matches the prediction to three digits at
both step sizes. Exact damped Muon is within $0.01$ of the prediction for
$r>1$ and $8$--$10\%$ below it for $r<1$, where the growing perturbation
pushes $\sigma/\tau$ out of the linear range of the filter. GD with
$r=1/1.1$, $1/0.9$, and $2$ gives $1.200$, $0.800$, and
$9.6\times10^{-7}$, against the predictions $1.2$, $0.8$, and $0$.

\begin{table*}[t]
    \centering
    \caption{CIFAR-10 top-mode amplification per update from $W_*+\delta$
    without momentum. The prediction is $|1-2/r|$.}
    \label{tab:cifar-local-factors}
    \small
    \begin{tabular}{@{}rrrrrr@{}}
        \toprule
        & & \multicolumn{2}{c}{Damped sign}
        & \multicolumn{2}{c}{Exact damped Muon}\\
        \cmidrule(lr){3-4}\cmidrule(l){5-6}
        $r$ & Prediction & $\eta=3\!\times\!10^{-5}$
        & $\eta=3\!\times\!10^{-4}$ & $\eta=3\!\times\!10^{-3}$
        & $\eta=3\!\times\!10^{-2}$\\
        \midrule
        $0.50$ & 3.000 & 2.999 & 3.000 & 2.756 & 2.756\\
        $0.70$ & 1.857 & 1.857 & 1.857 & 1.684 & 1.684\\
        $0.85$ & 1.353 & 1.353 & 1.353 & 1.215 & 1.215\\
        $0.95$ & 1.105 & 1.105 & 1.105 & 1.007 & 1.007\\
        $1.05$ & 0.905 & 0.905 & 0.905 & 0.896 & 0.896\\
        $1.20$ & 0.667 & 0.667 & 0.667 & 0.658 & 0.658\\
        $1.50$ & 0.333 & 0.333 & 0.333 & 0.324 & 0.324\\
        $2.00$ & 0.000 & $6.6\times10^{-5}$ & $6.1\times10^{-5}$
        & 0.006 & 0.006\\
        \bottomrule
    \end{tabular}
\end{table*}

\paragraph{Curvature probe.}
Panels~(a) and~(d) of Figure~\ref{fig:cifar-local-stability} use
checkpoints of the reference run at updates $0$, $10^2$, $10^3$, $10^4$,
$3\times10^4$, $10^5$, and $3\times10^5$. For each layer, we draw $200$
random coordinates $j$, fixed across checkpoints, and compute
$[\nabla^2 f(W_k)]_{jj}$ and $[\nabla^2 f(W_*)]_{jj}$ by Hessian--vector
products. We also take up to $48$ singular directions $D=u_iv_i^\top$ of
each checkpoint's layer gradient, with log-spaced indices $i$, and compute
$\langle D,\nabla^2 f(W_*)[D]\rangle$. Panel~(a) reports the median and
interquartile range of the ratios
$[\nabla^2 f(W_k)]_{jj}/[\nabla^2 f(W_*)]_{jj}$. Panel~(d) compares the
block maxima $d_\ell$ with the medians and $10$th--$90$th percentiles of
the coordinate and directional curvatures at $W_*$.

\subsection{Language-Model Pretraining}\label{app:exp-lm}
\paragraph{Models and data.}
The $124$M model ($124.0$M parameters) is a GPT-2-style decoder with $12$
layers, $12$ heads, width $768$, learned positional embeddings,
pre-LayerNorm blocks, GELU MLPs of width $3072$, no biases in linear
layers, and tied embeddings; the $30$M model ($30.1$M) has $6$ layers,
$6$ heads, and width $384$. We tokenize FineWeb-Edu
(sample-10BT)~\citep{penedo2024fineweb} with the GPT-2 tokenizer, hold
out $10^7$ tokens per model, and train on pools of $2\times10^9$ ($124$M)
and $3\times10^8$ ($30$M) tokens, sampling $64$ windows of $512$ tokens
per update. Sweeps use $3\times10^8$ tokens ($9{,}155$ updates) at $124$M
and $10^8$ ($3{,}051$) at $30$M; long runs use $10^9$ ($30{,}517$).
Validation uses $10$ fixed held-out batches every $200$ updates and $50$
at the end of the constant phase and of training; disjoint held-out test windows
give the same loss differences to within $0.003$.

\paragraph{Optimization.}
The hidden (attention and MLP) matrices use Muon with Nesterov momentum
$\mu=0.95$, $m\leftarrow\mu m+(1-\mu)g$, and input $G=(1-\mu)g+\mu m$.
With this convention, gradient descent with momentum is stable on a
quadratic of curvature $\lambda>0$ iff
$\eta\lambda<T(\mu)=2(1+\mu)/(1+\mu-2\mu^2)$, and $T(0.95)=26.9$. Five
quintic Newton--Schulz steps in bfloat16 give the approximate polar
factor $O_\ell$ of $G_\ell$; updates are scaled by the shape factor
$s_\ell=\sqrt{\max(1,m_\ell/n_\ell)}$. Embeddings and LayerNorm
parameters use AdamW (learning rate $6\times10^{-3}$, $\beta=(0.9,0.95)$,
no weight decay). Both optimizers warm up linearly over the first $2\%$
of updates, stay constant, and decay linearly to zero over the last
$20\%$. Training uses bfloat16 autocast on one NVIDIA GH200 GPU, with
seed $0$ unless stated.

\paragraph{Curvature estimation.}
The reference point $W_*$ for each model and learning rate is the iterate
before the final update of a Muon run with the same settings.
Hessian--vector products use float32 and one batch of $16$ training
windows. For each hidden matrix, $d_\ell$ is the largest Ritz value of
$20$ Lanczos steps on $\mathsf H_{\ell\ell}$;
$\Lambda=\lambda_{\max}(\mathsf H)$ and
$\rho_{\rm blk}=\lambda_{\max}(\mathsf D_{\rm blk}^{-1/2}\mathsf H
\mathsf D_{\rm blk}^{-1/2})$ use $40$ steps on all hidden matrices, and
$\rho_{\rm perm}$ is $\rho_{\rm blk}$ with the $d_\ell$ reassigned among
matrices of the same shape factor (Table~\ref{tab:lm-calib}). Ritz values
are lower bounds and $\mathsf H$ is indefinite, so these quantities
estimate the positive curvature at the reference point; they are not the
certified two-sided bounds of Section~\ref{sec:mdop-separation}. The
probe of Figure~\ref{fig:lm} and Appendix~\ref{app:lm-curv} uses the
$124$M reference run at $\eta=0.01$ after $2{,}289$, $4{,}578$, and
$9{,}155$ updates (the last is $W_*$), saved before the update so that
all quantities refer to the same point. For four matrices, we take the
$6$ largest, $6$ middle, and $6$ smallest singular directions
$E_i=u_iv_i^\top$ of the gradient (on $16$ batches of $32$ windows), the
momentum, and the Nesterov input, and use Hessian--vector products on one batch of $32$
held-out windows to compute $\kappa_i$ and the
associated Hessian row quantities.

\begin{table}[!htbp]
    \centering
    \caption{Curvature estimates at the reference points: $\Lambda$ and
    $\lambda_{\min}$ of the hidden-matrix Hessian, the coupling factors,
    the median block curvature, and, for damping, the median over matrices
    of $\tau_\ell/\sigma_{\rm med}$ at $r=1$, where $\sigma_{\rm med}$ is the
    median singular value of the momentum in the reference run.}
    \label{tab:lm-calib}
    \small
    \setlength{\tabcolsep}{2pt}
    \begin{tabular}{@{}llrrrrrr@{}}
        \toprule
        & $\eta$ & $\Lambda$ & $\lambda_{\min}$ & $\rho_{\rm blk}$
        & $\frac{\rho_{\rm perm}}{\rho_{\rm blk}}$ & med.\ $d_\ell$
        & $\frac{\tau_\ell}{\sigma_{\rm med}}$\\
        \midrule
        $124$M & $0.005$ & 15.85 & $-1.15$ & 20.0 & 21.2 & 0.0766 & 8.1\\
        $124$M & $0.01$  & 4.65  & $-0.93$ & 19.1 & 26.2 & 0.0183 & 6.6\\
        $124$M & $0.02$  & 1.24  & $-0.23$ & 19.8 & 25.1 & 0.0053 & 8.1\\
        $30$M  & $0.01$  & 16.2  & $-0.37$ & 11.5 & 29.5 & 0.243  & 18.2\\
        $30$M  & $0.04$  & 0.85  & $-0.05$ & 11.7 & 18.2 & 0.0128 & 14.6\\
        \bottomrule
    \end{tabular}
\end{table}

\paragraph{Damping and controls.}
Ignoring the coupling and $\beta$ terms and using a shared
stationary curvature weight $d_\ell$ within each matrix,
the spectral step of Section~\ref{sec:mdop-separation}
reduces to $\sigma/(d_\ell+2c\sigma)$, motivating damped
Muon with damping threshold $d_\ell/(2c)$.
Damped Muon returns
$F_\ell=O_\ell A_\ell(A_\ell+\tau_\ell I)^{-1}$ with
$A_\ell=\mathrm{sym}(O_\ell^\top G_\ell)$, which
approximates the filter $\sigma/(\sigma+\tau_\ell)$
and equals it for an exact polar factor and inverse.
The inverse uses $16$ Schulz iterations in float32.
We fix $\tau_\ell=r\eta s_\ell\rho_{\rm blk}d_\ell/T(\mu)$
using the peak learning rate $\eta$ and
$r\in\{1,1/2,1/8,1/32,1/128,1/512\}$.
For $\sigma_i\ll\tau_\ell$, an exact polar factor, and
the peak learning rate, damped Muon reduces approximately
to gradient descent with momentum and preconditioning matrix
$(r\rho_{\rm blk}/T(\mu))\,\mathsf D_{\rm blk}$,
so $r=1$ is the nominal stability boundary for the positive
curvature of the estimated local quadratic model.
The controls include permuted damping (reassigning the
$d_\ell$ among matrices of the same shape factor while
keeping $\rho_{\rm blk}$ fixed), fixed damping
$\tau=9.5\times10^{-6}$, and damping proportional to
the learning rate, $\tau=9.5\times10^{-4}\eta$.

\section{Supplementary Experiments}\label{app:supplementary-experiments}

\subsection{Additional CIFAR-10 Damping Variants}
\paragraph{Newton--Schulz implementation.}
Using the local probe in Appendix~\ref{app:experiment}, we test
damped Muon implemented with Newton--Schulz at $\eta=10^{-2}$.
Table~\ref{tab:cifar-ns-factors} gives the measured top-mode
amplification. The measured factors are below one at each of
the eight tested damping ratios, including the four ratios below
the boundary $r=1$ of the exact small-gradient model.
The implementation computes $O=\mathrm{NS}_5(G)$ and returns
$O\,\phi(\mathrm{sym}(O^\top G))$ with $\phi(A)=A(A+\tau I)^{-1}$, so the
approximate polar factor $O$ enters twice. When one mode dominates the
gradient, its normalized singular value is close to one, and five
quintic Newton--Schulz steps map it to about $0.70$. In the
small-gradient regime, the top-mode step is therefore about
$0.70^2\approx0.49$ times the exact one, consistent with a boundary near
$r\approx0.5$. The reduction varies with $r$, so we do not fit a single
factor.

\begin{table}[t]
    \centering
    \caption{CIFAR-10 top-mode amplification for Newton--Schulz
    damped Muon at $\eta=10^{-2}$. The damping ratio and the probe
    are as in Table~\ref{tab:cifar-local-factors}.}
    \label{tab:cifar-ns-factors}
    \small
    \begin{tabular}{@{}rr@{}}
        \toprule
        $r$ & Measured amplification\\
        \midrule
        $0.50$ & $0.9658$\\
        $0.70$ & $0.9207$\\
        $0.85$ & $0.4475$\\
        $0.95$ & $0.0173$\\
        $1.05$ & $0.3628$\\
        $1.20$ & $0.1200$\\
        $1.50$ & $0.3568$\\
        $2.00$ & $0.4571$\\
        \bottomrule
    \end{tabular}
\end{table}

\paragraph{Layerwise damping.}
We test layerwise damping with exact damped Muon at $\eta=10^{-2}$.
We use the block curvatures $d_\ell$ and the scaling factor
$\rho_{\rm blk}$ from Section~\ref{sec:exp-cifar}. For the
layerwise ratio $r_{\rm blk}$, we set
$\tau_\ell=r_{\rm blk}\eta\rho_{\rm blk}d_\ell/2$.
In the small-gradient approximation, the step subtracts
$\mathsf P_{\rm loc}^{-1}[\nabla f(W)]$, where
$\mathsf P_{\rm loc}=(r_{\rm blk}\rho_{\rm blk}/2)\mathsf D_{\rm blk}$.
The largest eigenvalue of
$\mathsf P_{\rm loc}^{-1/2}\mathsf H_*\mathsf P_{\rm loc}^{-1/2}$
is $2/r_{\rm blk}$. The measured factors at $r_{\rm blk}=0.85$,
$1.05$, and $1.5$ are $1.319$, $0.9065$, and $0.2217$, against the
predictions $1.353$, $0.905$, and $0.333$. The probe uses $v_{\rm top}$
of $\mathsf H_*$ and can combine several modes of the preconditioned
update, which explains the larger deviation at $r_{\rm blk}=1.5$.

\subsection{Shared and Direction-Dependent Damping}
We compare the two damping choices on a separable objective
$f(x)=\sum_{i=1}^{16}\phi_i(x_i)$ with
$\phi_i''=d_i+|\phi_i'|$. With the minimum of each term
normalized to zero at the origin, this family is
$\phi_i(t)=d_i(e^{|t|}-1-|t|)$, so $\phi_i''(0)=d_i$.
The coordinatewise curvature separation therefore holds with
stationary curvatures $d_i$, $c_\Omega=1$, and $\theta_\Omega=\beta_\Omega=0$.
The direction-dependent step is the diagonal
update~\eqref{eq:diag-unit-method} with these exact constants,
\[
    x_i^+=x_i-\frac{\phi_i'(x_i)}{d_i+2|\phi_i'(x_i)|},
\]
without tuning. The factor two comes from
$a_k=(I+\widehat C_\Omega)|\nabla f(x_k)|$, which bounds the gradient
throughout the update segment. The shared-damping step is
$x_i^+=x_i-\eta\,\phi_i'(x_i)/(\tau+|\phi_i'(x_i)|)$, and we report its
best count over $\eta\in\{0.25,0.5,1\}$ and $33$ log-spaced values of
$\tau$ from $10^{-4}$ to $10^4$. Both methods target
$f(x_k)/f(x_0)\le10^{-8}$ within $20{,}000$ updates.

In the curvature sweep, the $d_i$ are log-spaced with geometric mean
one and randomly assigned to coordinates, and the initial gradient
magnitudes alternate between $30$ and $0.03$. In the gradient sweep, all
$d_i=1$, and the initial gradient magnitudes are log-spaced upward from
$0.1$ and randomly assigned. The initial signs alternate in both
sweeps. Table~\ref{tab:separable-damping}
shows that the counts separate as stationary curvatures become
more dispersed. With equal stationary curvatures, tuned shared
damping needs fewer updates than the untuned diagonal update, which
keeps the factor two.

\begin{table}[t]
    \centering
    \caption{Updates to the target on the separable objective.
    Each row gives the spread $d_{\max}/d_{\min}$ in the curvature
    sweep and the initial gradient-magnitude spread in the
    gradient sweep. A dash denotes failure to reach the target
    within $20{,}000$ updates.}
    \label{tab:separable-damping}
    \small
    \begin{tabular}{@{}rrrrr@{}}
        \toprule
        & \multicolumn{2}{c}{Curvature sweep}
        & \multicolumn{2}{c}{Gradient sweep}\\
        \cmidrule(lr){2-3}\cmidrule(l){4-5}
        Spread & Per-mode & Shared & Per-mode & Shared\\
        \midrule
        $1$    & $10$ & $6$    & $3$  & $2$\\
        $10$   & $12$ & $33$   & $5$  & $4$\\
        $10^2$ & $14$ & $286$  & $8$  & $5$\\
        $10^3$ & $17$ & $2532$ & $13$ & $7$\\
        $10^4$ & $19$ & ---    & $17$ & $9$\\
        \bottomrule
    \end{tabular}
\end{table}

\subsection{Curvature Along Singular Directions in Pretraining}
\label{app:lm-curv}

These results use the curvature probe of
Appendix~\ref{app:exp-lm} ($124$M, $\eta=0.01$).

\paragraph{Scaling across bases and checkpoints.}
The log--log slopes against $\sigma_i$ are generally
close to $2$ for $\kappa_i$ and $1$ for the row quantities
across the three bases and checkpoints, with steeper
slopes for \texttt{h.11.mlp.c\_proj}
(Table~\ref{tab:lm-probe}).

\paragraph{Hessian rows.}
For weak singular directions, the diagonal curvature
is only $0.05\%$--$2\%$ of the within-matrix row norm.
For strong directions, the median absolute row sums
in the full matrix basis range from $1.9$ to $81$ times
$d_\ell$ across the four matrices.
These observations highlight the importance of coupling
in constructing curvature envelopes, although row norms
alone do not establish the corresponding Loewner bounds.

\paragraph{Two-point probe.}
We evaluate $\kappa_i$ along the singular directions
of the gradient at $W_k$, both at $W_k$ and at $W_*$,
using the same batch (Table~\ref{tab:lm-excess}).
Along the strong directions, curvature decreases much
less than the projected gradient magnitude.
Some weak directions at $W_k$ become steeper at $W_*$.
Thus, the scaling observed across directions does not
imply a proportional decrease in curvature along fixed
directions.

\paragraph{Gradient noise.}
Within a matrix, $\kappa_i/\sigma_i^2$ varies by at most
a factor of $6$, except for the strong directions of
\texttt{h.11.mlp.c\_proj}, while $\sigma_i$ spans
$3$--$4$ orders of magnitude.
This is consistent with gradient noise being aligned
with the positive-curvature structure of the Hessian,
although we do not estimate the covariance directly.

\begin{table}[!htbp]
    \centering
    \caption{Log--log slopes against $\sigma_i$ of the
    directional curvature $\kappa_i$, within-matrix row norm,
    absolute within-matrix row sum, and row norm in other
    parameters. Ranges are over three bases (gradient,
    momentum, and Nesterov input) and three checkpoints
    ($124$M, $\eta=0.01$).
    Three of the $648$ directions have $\kappa_i\le0$
    and are omitted from the curvature fits.}
    \label{tab:lm-probe}
    \footnotesize
    \setlength{\tabcolsep}{2pt}
    \resizebox{\columnwidth}{!}{%
    \begin{tabular}{@{}lrrrr@{}}
        \toprule
        Matrix & $\kappa_i$ & Row norm & Row sum & Other\\
        \midrule
        \texttt{h.1.attn.c\_attn}
        & $2.00$--$2.20$ & $1.01$--$1.11$
        & $0.87$--$0.98$ & $0.82$--$0.99$\\
        \texttt{h.6.attn.c\_attn}
        & $1.85$--$2.03$ & $0.88$--$0.98$
        & $0.77$--$0.90$ & $0.81$--$0.94$\\
        \texttt{h.6.mlp.c\_fc}
        & $1.85$--$2.14$ & $0.91$--$0.98$
        & $0.90$--$0.97$ & $0.41$--$0.93$\\
        \texttt{h.11.mlp.c\_proj}
        & $1.80$--$2.68$ & $1.21$--$1.84$
        & $1.09$--$1.48$ & $1.11$--$1.59$\\
        \bottomrule
    \end{tabular}%
    }
\end{table}

\begin{table}[!htbp]
    \centering
    \caption{Two-point probe along the singular directions
    of the gradient at $W_k$
    ($124$M, $\eta=0.01$, $k=2{,}289$ / $4{,}578$).
    S, M, and W denote ratios of median directional
    curvatures at $W_k$ to those at $W_*$ for the six
    strong, middle, and weak directions.
    Uniform denotes $(\|W_*\|_F/\|W_k\|_F)^2$.
    The last column reports the relative projected gradient
    magnitude at $W_*$ along the strong directions.
    The Nesterov basis gives similar results.}
    \label{tab:lm-excess}
    \footnotesize
    \setlength{\tabcolsep}{1.5pt}
    \resizebox{\columnwidth}{!}{%
    \begin{tabular}{@{}lrrrrr@{}}
        \toprule
        Matrix & S & M & W & Uniform & $|g_*|/\sigma_i$\\
        \midrule
        \texttt{h.1.attn.c\_attn}
        & 3.6/1.4 & 0.33/0.55 & 0.02/0.05
        & 3.7/1.8 & 0.09/0.12\\
        \texttt{h.6.attn.c\_attn}
        & 2.9/1.2 & 1.8/1.2 & 0.49/0.51
        & 3.6/1.8 & 0.09/0.20\\
        \texttt{h.6.mlp.c\_fc}
        & 3.3/1.6 & 0.92/1.5 & 0.39/0.34
        & 3.3/1.7 & 0.11/0.23\\
        \texttt{h.11.mlp.c\_proj}
        & 1.1/0.97 & 0.41/0.50 & 0.08/0.23
        & 3.6/1.7 & 0.31/0.34\\
        \bottomrule
    \end{tabular}%
    }
\end{table}

\subsection{Spectral Damping in Pretraining}
\label{app:lm-damping}

\paragraph{Damping sweep.}
When Muon is stable, increasing $r$ generally increases
the final validation loss (Table~\ref{tab:lm-sweep}).
At fixed $r$, the fraction of singular values above
$\tau_\ell$ and the relative update norm are similar
across learning rates for the $124$M model, unlike fixed
$\tau$ or $\tau\propto\eta$.

For fixed damping, the loss differences are $+0.000$
and $-0.002$ at $\eta=0.01$ and $0.02$, with fractions
of singular values above $\tau_\ell$ of $0.87$ and
$0.79$, respectively.
For damping proportional to $\eta$, the corresponding
differences are $+0.001$ and $+0.003$ at $\eta=0.005$
and $0.02$, with fractions $0.96$ and $0.63$.
Permuted damping at $\eta=0.01$ gives loss increases
of $0.036$ and $0.022$ at $r=1/8$ and $1/32$,
compared with $0.026$ and $0.011$ under curvature-aware
damping.

\paragraph{Constant learning rate.}
At a constant learning rate $\eta=0.04$
($30$M, $10^8$ tokens, two seeds), damping increases
the final validation loss by approximately $0.010$,
$0.05$, and $0.10$ at $r=1/32$, $1/8$, and $1$,
respectively.
All runs are still descending at the end of training.
Thus, we find no benefit from damping within this
training budget, even without learning-rate decay.

\paragraph{Damping at large learning rates.}
In the long $124$M runs ($10^9$ tokens), fixed damping
$\tau=9.5\times10^{-6}$ changes the final validation loss
from $3.4002$ to $3.4086$ at $\eta=0.005$, from $3.4345$
to $3.4048$ at $\eta=0.01$, and from $5.4757$ to
$3.4428$ at $\eta=0.02$.
These results illustrate that spectral damping can
stabilize training at large learning rates, but need
not improve performance when Muon is already stable.

\begin{table*}[t]
    \centering
    \caption{Damping sweep in the short runs where Muon
    remains stable.
    Left: final validation loss differences relative to Muon.
    The Muon losses are $3.5815$, $3.5789$, and $3.5905$
    for $124$M, and $4.0855$ and $4.1159$ for $30$M,
    in the listed learning-rate order.
    A second seed at $124$M and $\eta=0.01$ gives $3.5817$.
    Right: fraction of momentum singular values above
    $\tau_\ell$ and relative update norms for $124$M,
    in the same learning-rate order.}
    \label{tab:lm-sweep}
    \small
    \begin{tabular}{@{}rrrrrrrr@{}}
        \toprule
        & \multicolumn{3}{c}{$124$M, $\Delta$ loss}
        & \multicolumn{2}{c}{$30$M, $\Delta$ loss}
        & \multicolumn{2}{c}{$124$M}\\
        \cmidrule(lr){2-4}
        \cmidrule(lr){5-6}
        \cmidrule(l){7-8}
        $r$ & $\eta=0.005$ & $0.01$ & $0.02$
        & $\eta=0.01$ & $0.04$
        & Share $\sigma>\tau_\ell$ & Update norm\\
        \midrule
        $1$
        & --- & $+0.077$ & ---
        & $+0.173$ & $+0.101$
        & $-/0.21/-$ & $-/0.30/-$\\
        $1/2$
        & --- & $+0.048$ & ---
        & $+0.119$ & $+0.076$
        & $-/0.34/-$ & $-/0.38/-$\\
        $1/8$
        & $+0.033$ & $+0.026$ & $+0.014$
        & $+0.077$ & $+0.043$
        & $0.57/0.60/0.59$ & $0.53/0.55/0.56$\\
        $1/32$
        & $+0.014$ & $+0.011$ & $+0.002$
        & $+0.043$ & $+0.011$
        & $0.76/0.78/0.80$ & $0.71/0.73/0.73$\\
        $1/128$
        & $+0.005$ & $+0.005$ & $+0.001$
        & $+0.019$ & $+0.001$
        & $0.88/0.89/0.90$ & $0.85/0.86/0.86$\\
        $1/512$
        & $-0.001$ & $-0.001$ & $+0.004$
        & $+0.007$ & $-0.003$
        & $0.96/0.97/0.97$ & $0.94/0.94/0.95$\\
        \bottomrule
    \end{tabular}
\end{table*}
\section{Extension to Locally Lipschitz Gradients}
\label{app:local-lipschitz-moduli}

Let \(f\in C_{\mathrm{loc}}^{1,1}(\mathbb R^n)\) have a nonempty
stationary set \(\mathcal S=\{x:\nabla f(x)=0\}\).
For a nonempty compact set \(\Omega\subseteq\mathbb R^n\), define
\[
 \mathcal P(\Omega)
 :=\bigcup_{x\in\Omega}\operatorname{proj}_{\mathcal S}(x),
 \quad
 \operatorname{proj}_{\mathcal S}(x)
 :=\operatorname*{arg\,min}_{z\in\mathcal S}\|x-z\|.
\]
By the argument of Lemma~\ref{lem:compact-stationary-projections},
\(\mathcal P(\Omega)\) is nonempty and compact.

\subsection{Scalar Curvature Separation}
\label{app:lip-scalar}
The pointwise Lipschitz modulus of the gradient is
\[
 c_f(x)=\limsup_{\substack{u,v\to x\\u\ne v}}\frac{\|\nabla f(u)-\nabla f(v)\|}{\|u-v\|}.
\]
If \(f\) is \(C^2\) near \(x\), then \(c_f(x)=\|\nabla^2f(x)\|\).
We define the stationary and excess curvatures by
\begin{align*}
 \Gamma_\Omega&=\max_{z\in\mathcal P(\Omega)}c_f(z),\\
 \omega_\Omega(t)&=\sup_{\substack{x\in\Omega\\\|\nabla f(x)\|\le t}}
                   (c_f(x)-\Gamma_\Omega)_+\qquad
                   \forall t\ge0 .
\end{align*}
Then the scalar separation of Section~\ref{sec:scalar} becomes
\[
 c_f(x)\le\Gamma_\Omega+\omega_\Omega(\|\nabla f(x)\|)\qquad
                   \forall x\in\Omega .
\]
The modulus \(c_f\) is upper semicontinuous since it is the limit of
Lipschitz constants on shrinking balls. Any sequence in \(\Omega\)
with \(\nabla f(x_k)\to0\) has a subsequence converging to a point of
\(\Omega\cap\mathcal S\subseteq\mathcal P(\Omega)\). It follows that
\(\omega_\Omega(t)\to\omega_\Omega(0)=0\) as \(t\downarrow0\).
On a segment \([u,v]\subseteq\Omega\), put
\(G_{u,v}=\max_{x\in[u,v]}\|\nabla f(x)\|\). Integration then gives
\[
 \|\nabla f(v)-\nabla f(u)\|
 \le [\Gamma_\Omega+\omega_\Omega(G_{u,v})]\|v-u\|.
\]

For quantification, suppose that every \(x\in\Omega\) admits
\(z\in\operatorname{proj}_{\mathcal S}(x)\) satisfying
\[
 c_f(x)-c_f(z)\le M_\Omega\|x-z\|,\quad
 \|x-z\|\le\kappa_\Omega^{-1}\|\nabla f(x)\|
\]
for \(M_\Omega\ge0\) and \(\kappa_\Omega>0\). Taking the supremum
in the definition of \(\omega_\Omega\) gives
\(\omega_\Omega(t)\le H_\Omega t\), where \(H_\Omega=M_\Omega/\kappa_\Omega\).
Under the boundary and initialization conditions of
Theorem~\ref{thm:scalar-descent}, the adaptive step~\eqref{eq:scalar-step}
with this \(H_\Omega\) attains the Euclidean stationarity
bound~\eqref{eq:scalar-rate}.

\subsection{Diagonal Curvature Separation}
\label{app:lip-diag}
For coordinate \(i\), use the maximum norm on the input and define
\[
 [c_f(x)]_i
 :=\limsup_{\substack{u,v\to x\\u\ne v}}
 \frac{|\partial_i f(u)-\partial_i f(v)|}{\|u-v\|_\infty}.
\]
On a \(C^2\) neighborhood,
\([c_f(x)]_i=\sum_\ell|\partial_{i\ell}^2 f(x)|\), the absolute
row sum in Section~\ref{sec:diagonal-curvature}.
For \(a\in\mathbb R_+^n\), define
\begin{align*}
 [d_\Omega]_i
 &:=\max_{z\in\mathcal P(\Omega)}[c_f(z)]_i,\\
 [e_\Omega(a)]_i
 &:=\sup_{\substack{x\in\Omega\\|\nabla f(x)|\le a}}
       ([c_f(x)]_i-[d_\Omega]_i)_+.
\end{align*}
Then \(c_f(x)\le d_\Omega+e_\Omega(|\nabla f(x)|)\), and
upper semicontinuity of each coordinate function \([c_f(\cdot)]_i\)
gives \(e_\Omega(a)\to0\) as \(a\to0\).
The diagonal curvature envelope is
\[
\begin{gathered}
 B_\Omega(a)=D_\Omega+\mathcal E_\Omega(a),\\
 D_\Omega:=\operatorname{Diag}(d_\Omega),
 \qquad
 \mathcal E_\Omega(a):=\operatorname{Diag}(e_\Omega(a)).
\end{gathered}
\]
To state the pointwise two-sided bound, define the directional modulus
\[
 \ell_{\nabla f}(x;h,w)=\limsup_{\substack{y\to x\\t\to0,\ t\ne0}}
   \frac{|\langle\nabla f(y+th)-\nabla f(y),w\rangle|}{|t|}.
\]
For \(x\in\Omega\) and \(B=B_\Omega(|\nabla f(x)|)\), one has
\[
 \ell_{\nabla f}(x;h,w)\le\|h\|_B\|w\|_B \qquad\forall h,w\in\mathbb R^n.
\]
Indeed, on a small ball about \(x\), mollifying \(f\) preserves the
coordinate Lipschitz bounds \([c_f(x)]_i+\delta\).
The symmetric Hessian of the mollification is bounded on both sides
by its absolute row sums. Integrating along the increment in
\(\ell_{\nabla f}\), then letting the mollification radius and \(\delta\) tend
to zero, gives the displayed bound. Integration along \([u,v]\)
yields~\eqref{eq:diagonal-grad-gs-bilinear} with
\([a]_i=\max_{z\in[u,v]}|[\nabla f(z)]_i|\).

Suppose every \(x\in\Omega\) admits
\(z\in\operatorname{proj}_{\mathcal S}(x)\) such that, for entrywise
nonnegative \(M,T\in\mathbb R^{n\times n}\),
\[
 c_f(x)-c_f(z) \le M|x-z|,\qquad |x-z| \le T|\nabla f(x)|.
\]
Then \(e_\Omega(a)\le MTa\), and hence
\(\mathcal E_\Omega(a)\preceq\operatorname{Diag}(MTa)\).
Use \(Q=MT\) in~\eqref{def:row-envelope-simplified-coefficients}.
For the coordinate update, the coupling condition
\eqref{eq:diag-unit-coupling} takes the form
\[
\begin{aligned}
&\limsup_{\substack{y\to x\\t\to0,\ t\ne0}}\frac{|[\nabla f(y+t{\bf e}_\ell)]_i-[\nabla f(y)]_i|}{|t|}\\
&\le [C_\Omega]_{i\ell}
     [\widehat B_\Omega(|\nabla f(x)|)]_{\ell\ell},
\end{aligned}
\]
where \({\bf e}_\ell\) is the \(\ell\)-th coordinate vector.
Under this condition and the remaining hypotheses on \(\Omega,x_0\)
in Theorem~\ref{thm:diagonal-descent}, the preconditioned
update~\eqref{eq:diag-unit-method} satisfies~\eqref{eq:diag-unit-rate}.

\subsection{Diagonal Operator Curvature Separation}
\label{app:lip-block}
Fix an orthogonal decomposition
\(\mathbb R^n=\bigoplus_{i=1}^s\mathbb V_i\)
with projectors \(\Pi_i\). When \(n=pq\), identify \(\mathbb R^n\)
with \(\mathbb R^{p\times q}\) by vectorization.
Define
\[
 [|Z|_\Pi]_i:=\|\Pi_i Z\|_F,
 \qquad
 \|Z\|_{\Pi,\infty}:=\max_i\|\Pi_i Z\|_F.
\]
The modulus on block \(i\) is
\[
 [c_f^\Pi(X)]_i
 :=\limsup_{\substack{U,V\to X\\U\ne V}}
 \frac{\|\Pi_i(\nabla f(U)-\nabla f(V))\|_F}
      {\|U-V\|_{\Pi,\infty}}.
\]
If \(f\) is \(C^2\) near \(X\), then this is the norm of
\(\Pi_i\nabla^2 f(X)\) from \(\|\cdot\|_{\Pi,\infty}\) to
\(\|\cdot\|_F\). It is bounded above by the block row sum in
Section~\ref{sec:mdop-separation}. For \(a\in\mathbb R_+^s\), define
\begin{align*}
 [d_\Omega^\Pi]_i
 &:=\max_{Z\in\mathcal P(\Omega)}[c_f^\Pi(Z)]_i,\\
 [e_\Omega^\Pi(a)]_i
 &:=\sup_{\substack{X\in\Omega\\|\nabla f(X)|_\Pi\le a}}
       \bigl([c_f^\Pi(X)]_i-[d_\Omega^\Pi]_i\bigr)_+.
\end{align*}
Letting \(\mathsf D(b)=\sum_i b_i\Pi_i\), we obtain the separation
\begin{align*}
 \mathsf B_\Omega^\Pi(a)&=\mathsf D(d_\Omega^\Pi)+
                              \mathsf D(e_\Omega^\Pi(a)),\\
 c_f^\Pi(X)&\le d_\Omega^\Pi+e_\Omega^\Pi(|\nabla f(X)|_\Pi).
\end{align*}
Each block modulus is upper semicontinuous, so \(e_\Omega^\Pi(a)\to0\)
as \(a\to0\). With \(B=\mathsf B_\Omega^\Pi(|\nabla f(X)|_\Pi)\) and the
Frobenius inner product in \(\ell_{\nabla f}\), one has
\[
 \ell_{\nabla f}(X;Z,W)\le\|Z\|_B\|W\|_B.
\]
To see this, set \(D_\delta=\mathsf D(c_f^\Pi(X))+\delta I\).
On a small ball, the Hessian \(H\) of a mollification of \(f\)
satisfies
\[
 \|\Pi_i H\|_{\Pi,\infty\to F}\le[c_f^\Pi(X)]_i+\delta.
\]
Thus \(D_\delta^{-1}H\) is a contraction in the block maximum norm.
Its symmetric conjugate \(D_\delta^{-1/2}HD_\delta^{-1/2}\)
has spectrum in \([-1,1]\). Passing to the limit as in
Appendix~\ref{app:lip-diag} gives the pointwise bound and the
segment estimate~\eqref{eq:mdop-grad-gs-bilinear}.

For the quantitative bound, assume that each \(X\in\Omega\) admits
\(Z\in\operatorname{proj}_{\mathcal S}(X)\) such that
\[
 \begin{aligned}
 c_f^\Pi(X)-c_f^\Pi(Z)&\le M_\Pi|X-Z|_\Pi,\\
 |X-Z|_\Pi&\le T_\Pi|\nabla f(X)|_\Pi
 \end{aligned}
\]
for entrywise nonnegative \(M_\Pi,T_\Pi\in\mathbb R^{s\times s}\).
Then \(e_\Omega^\Pi(a)\le M_\Pi T_\Pi a\).
Use \(Q=M_\Pi T_\Pi\)
in~\eqref{def:mdop-structured-coefficients}.
The block coupling condition~\eqref{eq:mdop-coupling} becomes
\[
 [\lambda^\Pi(X)]_{i\ell}
 \le[C_\Omega]_{i\ell}\,[b(|\nabla f(X)|_\Pi)]_\ell,
\]
where
\[
 [\lambda^\Pi(X)]_{i\ell}
 :=\limsup_{\substack{U,V\to X,\ U\ne V\\U-V\in\mathbb V_\ell}}
 \frac{\|\Pi_i(\nabla f(U)-\nabla f(V))\|_F}{\|U-V\|_F}.
\]
If these conditions hold for each decomposition chosen at an
iterate and held fixed along its step,
Theorem~\ref{thm:mdop-descent} gives the
update~\eqref{eq:mdop-update} and its preconditioned
stationarity bound~\eqref{eq:mdop-rate} under the same boundary
and initialization conditions.

\end{document}